\documentclass[pdflatex,sn-mathphys-num]{sn-jnl}

\usepackage{graphicx}
\usepackage{multirow}
\usepackage{amsmath,amssymb,amsfonts}
\usepackage{amsthm}
\usepackage{mathtools}
\usepackage{bm}
\usepackage{booktabs}
\usepackage{array}
\usepackage{siunitx}
\usepackage{physics}
\usepackage{algorithm}
\usepackage{algorithmicx}
\usepackage{algpseudocode}
\usepackage{enumitem}
\usepackage{xcolor}
\usepackage{float}
\usepackage{placeins}
\usepackage{tikz}
\usetikzlibrary{shapes,arrows,positioning,calc,patterns,decorations.pathreplacing}
\usepackage{pgfplots}
\pgfplotsset{compat=1.17}

\newcommand{\gfdm}{GFDM}
\newcommand{\fcgfdm}{FC-GFDM}
\newcommand{\edfm}{EDFM}
\newcommand{\tpfa}{TPFA}
\newcommand{\mpfao}{MPFA-O}

\begin{document}

\title[Flux-Constrained GFDM for Fractured Reservoir Simulation]
{A Flux-Constrained Generalized Finite Difference Method for Fractured Reservoir Simulation}

\author[1]{\fnm{Aaron} \sur{Tellez}}
\author[2]{\fnm{Aymen} \sur{Laadhari}}
\author[3]{\fnm{Hadi} \sur{Hajibeygi}}
\author*[1]{\fnm{Mohammed} \sur{Al Kobaisi}}\email{mohammed.alkobaisi@ku.ac.ae}

\affil[1]{\orgdiv{Chemical and Petroleum Engineering Department},
  \orgname{Khalifa University of Science and Technology},
  \orgaddress{\city{Abu Dhabi}, \postcode{127788}, \country{United Arab Emirates}}}
\affil[2]{\orgdiv{Department of Mathematics},
  \orgname{Khalifa University of Science and Technology},
  \orgaddress{\city{Abu Dhabi}, \postcode{127788}, \country{United Arab Emirates}}}
\affil[3]{\orgdiv{Department of Geoscience and Engineering},
  \orgname{Delft University of Technology},
  \orgaddress{\city{Delft}, \country{The Netherlands}}}

\abstract{
Meshless methods based on generalized finite difference formulations (\gfdm{}) offer compelling advantages for reservoir simulation by eliminating global mesh generation and enabling arbitrary point placement. However, standard \gfdm{} implementations fail to enforce local mass conservation. We develop a flux-constrained \gfdm{} (\fcgfdm{}) that achieves local mass conservation through constrained meshless operators without sacrificing geometric flexibility, and extend it to fractured reservoirs via the embedded discrete fracture modeling (\edfm{}) framework.
For each node, the method defines a local support domain and performs Delaunay triangulation within this region to construct control volumes as dual cells connecting circumcenters or centroids of sharing tetrahedra. This local construction requires no global mesh connectivity, enabling arbitrary point addition or removal without re-meshing. The perpendicular bisector (PEBI) nature of circumcenter-based dual cells provides natural orthogonality for efficient two-point flux approximations.
Meshless operators are formulated through constrained Moving Least Squares where stencil coefficients minimize the weighted Taylor residual subject to the prescribed discrete flux balance over the control volume. 
For matrix-fracture interaction, the method employs \edfm{} to represent fractures as 2D surfaces embedded within the 3D matrix point distribution. The rotation-invariant nature of meshless operators eliminates directional bias in coupling calculations and significantly simplifies handling of arbitrarily oriented and intersecting fractures. Multi-point schemes addressing non-orthogonal geometries and full-tensor anisotropic permeability are presented.
Numerical tests are carefully designed to showcase the conservation property and spatial discretization accuracy across irregular point distributions. The results indicate that our \fcgfdm{} can be practical for a diverse set of simulation problems.
}


\maketitle

\section{Introduction}
\label{sec:intro}

The contemporary subsurface energy landscape is experiencing a fundamental
transformation as the industry evolves from conventional hydrocarbon
extraction to integrated subsurface energy resource management. This
paradigm shift encompasses enhanced oil recovery (EOR) operations in
massive mature fields, unconventional reservoir development, enhanced
geothermal systems (EGS), and subsurface storage solutions for natural gas
and hydrogen. Central to all these applications is the omnipresent influence
of fracture networks, which fundamentally control fluid
flow, storage capacity, and recovery efficiency, and present both challenges
and opportunities whose complex and dynamic behavior across multiple scales
and orientations demands advanced modeling capabilities.

The distinct paradigms of naturally fractured reservoir (NFR) simulation
have evolved through three broad categories. Continuum approaches, from the
Warren and Root double porosity model~\cite{warren1963} and its Kazemi
extension~\cite{kazemi1976} to the Multiple Interacting Continua
concept~\cite{pruess1985,wu1988}, are computationally efficient but are
limited by their inability to represent distinct large scale fractures and
faults individually and by the inherent challenges in determining accurate
shape factors. \label{rsp:dfn}Discrete fracture network (DFN) models~\cite{karimi2004,berrone2013}
address this by representing every fracture individually on unstructured grids, but require the matrix mesh to conform to every fracture
surface, producing excessively small grid cells near intersections and tips
that make fracture conforming meshing prohibitively expensive at field
scale. To overcome this meshing burden, Lee et al.~\cite{lee2001} proposed
a hierarchical approach in which long fractures are modeled explicitly as
embedded fluid conduits connected to the matrix through non-neighboring
connections (NNCs), with fracture and matrix discretizations generated
independently, establishing what became the embedded discrete fracture
modeling (\edfm{}) framework. Moinfar et al.~\cite{edfmclassic} formalized
this into a fully 3D compositional setting with NNC transmissibilities
evaluated analytically from local geometry, without requiring the matrix
mesh to conform to any fracture surface. T\c{e}ne et al.~\cite{tene2017}
further addressed the inaccuracy of \edfm{} for low conductivity fractures
through the projection based pEDFM formulation, which modifies the local
transmissibility stencil to correctly handle fractures across the full
spectrum of conductivity contrasts. 

The preferred attributes for the discretization of the flow equation, usually an elliptic partial differential equation (PDE), are local flux balance, flexibility, symmetric and positive definite discretization matrix, monotonicity, accuracy in fine and coarse grids. Classical
discretization candidates that target some of these attributes span several
families: finite difference methods~\cite{coats1967} approximate
derivatives via truncated Taylor expansions on structured stencils, offering
simplicity but failing on complex geometries and full tensor permeability;
finite element methods~\cite{mcmichael1973} seek a weak solution
over piecewise polynomial spaces on unstructured grids, but require
postprocessing to recover local flux balance and lose accuracy at
permeability discontinuities~\cite{hou1997}; mixed and control volume finite
element methods~\cite{wheeler2006,klausen2004} retain the first order
flux conservation structure explicitly. Local conservation has also been addressed using an Eulerian weak Galerkin method for mixed-dimensional Darcy flow~\cite{laadhari2027}, combining implicit fractures, projected tangential weak gradient operators and Lagrange multiplier matrix--fracture coupling. Finite
volume methods (FVM) remain the de facto standard in industrial reservoir
simulation~\cite{aziz1979}, since they enforce local conservation directly
by balancing fluxes across the faces of each control volume and accommodate
diverse cell geometries.  In its simplest and most widely used form, the
two-point flux approximation, the flux across a face depends only on the two
adjoining cell pressures; this is exact on K-orthogonal grids but loses
consistency once the permeability becomes a full tensor or the grid turns
non-K-orthogonal, leaving a grid orientation error that persists under
refinement.  The multipoint flux approximation (MPFA) was developed to lift
this restriction: Aavatsmark et al.~\cite{aavatsmark1996} introduced a
control volume scheme for inhomogeneous, anisotropic media on non-K-orthogonal
quadrilateral grids, and Edwards and Rogers~\cite{edwards1998} established
the flux continuous formulation for the general tensor pressure equation,
together rendering FVM consistent across a range of permeability
tensors seen in practical problems\label{rsp:mono}, although multipoint
methods suffer from monotonicity issues in general~\cite{aavatsmark2002}.  This combination of local conservation and
geometric generality also makes FVM the natural host for \edfm{}, where it
is routinely deployed on structured and unstructured grids.  Yet, building conforming grids for complex reservoir geometries, irregular boundaries, and multiple intersecting fracture networks
is a substantial burden, one that only grows in three-dimensional \edfm{}
settings.

An alternative to the classical mesh based workflows are meshfree methods,
which replace the globally connected mesh with a point cloud of nodes
distributed either regularly or arbitrarily across the computational domain,
whose coordinates alone constitute the spatial discretization. In this work,
the generalized finite difference method (\gfdm{}) is selected as the
backbone for the meshfree framework. Introduced by Jensen~\cite{jensen1972}
and further developed by Liszka and Orkisz~\cite{liszka1980} through a weighted
least squares Taylor expansion, \gfdm{} reconstructs differential operators
at each node from a local influence domain of neighbors without any global
mesh~\cite{benito2001,gavete2003}. Rao et al.~\cite{rao2022a,rao2022}
demonstrated its practical viability for two phase porous flow and fractured
reservoirs on regular point distributions, establishing that fractures can be discretized as
independent lower dimensional point sets embedded in a 2D matrix cloud.

However, the most fundamental challenge for applying \gfdm{} in reservoir simulation
is the lack of local mass conservation. Conservation of mass and Dirac source/sink terms are imperative in transport solutions to avoid smeared saturation fronts and growing material balance errors. In \gfdm{}, the transmissibility is computed locally at each node, where interface fluxes are not guaranteed to be equal and opposite. In consequence, conventional meshfree approaches are conservative only in limited cases where
the point distribution is uniform, which stalls the widespread adoption of the method.

Hitherto, only limited attempts to enforce conservation in meshless settings have been made. Chiu et al.~\cite{chiu2012}
enforced a volume weighted symmetry condition on the
differential operator stencil coefficients, requiring a globally coupled coefficient construction that can be costly for large or dynamic point clouds.
Rao et al.~\cite{rao2022} developed the Extended Finite Volume Method (EFVM), which uses virtual nodes to improve meshless operators' accuracy with a volume weighted condition on transmissibilities to recover local conservation. However, this condition only holds for large, symmetric, and regular distributed point clouds.
\label{rsp:suchde}Suchde et al.~\cite{suchde2017,suchde2018} introduced local control cells, built from the local Delaunay triangulation of each support, and added to the monomial conditions of the stencil the flux balance of the field at the previous time level. Conservation is therefore approximate for the new implicit field~\cite{suchde2018}, and the operator is recomputed at every time step. Moreover, its particular two-point diffusion flux approximation can be inaccurate for large coefficient jumps and non-K-orthogonal cell pairs~\cite{suchde2018}. More sophisticated fluxes are explicitly allowed, so this is a limitation of the illustrated flux choice rather than the full framework. The comparison herein concerns the local formulation discussed in detail in Section~\ref{sec:fcmeshless}. Later work by Kraus et al.~\cite{kraus2023} constructs a conservative diffusion operator on locally computed Voronoi cells with harmonic coefficient averaging for discontinuous diffusivity.

\label{rsp:inthiswork}In this work, we develop a novel flux-constrained generalized finite difference
method (\fcgfdm{}), which enforces strict local mass conservation on meshless coefficients for
arbitrary cloud points, under the local rank and shared-flux conditions stated below. The method augments the weighted least squares Taylor
system with a Karush--Kuhn--Tucker (KKT)~\cite{karush1939,kuhn1951} flux balance constraint derived from a local flux approximation at
the shared faces of the volume stencils, either a two-point flux approximation
or, for non-K-orthogonal settings, a multipoint flux approximation (\mpfao{}).
A flux consistency identity proves that \fcgfdm{} recovers the target
scheme for any pressure field. Moreover, we extend our method to fractured reservoirs via \edfm{}, with  computed matrix--fracture NNC transmissibilities
appended to the conservation balance without modifying the matrix stencil. 

\label{rsp:contrib}This work addresses meshless local mass conservation for Eulerian frames in reservoir simulation. The main contributions are summarized as follows:
\begin{itemize}
\item A field-independent, coefficient-wise flux constraint that reproduces a prescribed conservative finite-volume target for every pressure field. For fixed geometry and absolute permeability, the mobility-independent coefficients are computed once.
\item A common formulation for two-point and multipoint flux targets, with the latter accommodating full-tensor permeability and non-K-orthogonal dual cells.
\item An extension to two-phase flow in fractured reservoirs through embedded discrete fracture modeling, with conservative matrix--fracture exchange.
\end{itemize}

The remainder of the paper is structured as follows.
Section~\ref{sec:models} presents the two phase flow and \edfm{} governing
equations and the \gfdm{} formulation.
Section~\ref{sec:fcmeshless} develops the \fcgfdm{} framework: dual cell
construction, KKT constrained operators, \tpfa{} and \mpfao{} variants,
flux consistency proof, and \edfm{} coupling.
Section~\ref{sec:experiments} reports the numerical experiments and comparisons to the FV counterpart. Finally, some concluding remarks are outlined in Section~\ref{sec:conclusion}.

\section{Governing Equations and Meshless Formulation}
\label{sec:models}

\subsection{Flow and Transport Equations}

For a general two phase (oil--water) flow model in a single porosity matrix
domain $\Omega \subset \mathbb{R}^{n}$, we assume isothermal conditions,
Darcy flow, incompressible fluid phases and rock, and negligible capillary
forces such that $p_{o}=p_{w}=p$ everywhere.  The mass conservation equation for isothermal
Darcy flow of phase $\alpha\in\{o,w\}$, neglecting gravity, is written as
\begin{equation}
  \nabla \cdot
    \!\left(\frac{k\,k_{r\alpha}}{\mu_{\alpha}}\,\nabla p\right)
  + \bar{q}_{\alpha}
  = \frac{\partial}{\partial t}\!\left(\phi\,S_{\alpha}\right),
  \qquad \Omega \subset \mathbb{R}^{n},
  \label{eq:phase_mass}
\end{equation}
where $k$ denotes the absolute permeability, the material parameter of the
porous medium, while $k_{r\alpha}(S_{\alpha})$ is the saturation dependent
relative permeability of phase $\alpha$, $\mu_{\alpha}$ the viscosity of
phase $\alpha$, $p$ the pressure common to both phases, $t$ the time,
$S_{\alpha}$ the saturation of phase $\alpha$, $\phi$ the reservoir porosity,
and $\bar{q}_{\alpha}$ a volumetric source or sink term that can represent
either a production well or an injection well.  The formation volume factor
is tacitly set to unity throughout, consistent with the incompressibility
assumption.

Adding the respective phase mass equations and invoking the saturation
constraint $S_{w}+S_{o}=1$ at all times yields the pressure equation, which
is elliptic by form:
\begin{equation}
  \nabla \cdot \bigl(k\,\lambda_{t}\,\nabla p\bigr)
  + q_{t} = 0,
  \label{eq:pressure}
\end{equation}
where the phase mobilities are
$\lambda_{w}=k_{rw}(S_{w})/\mu_{w}$ and
$\lambda_{o}=k_{ro}(S_{w})/\mu_{o}$, with $k_{rw}(S_{w})$ and
$k_{ro}(S_{w})$ functions of water saturation; the total mobility is
$\lambda_{t}=\lambda_{w}+\lambda_{o}$ and the total source or sink is
$q_{t}=\bar{q}_{w}+\bar{q}_{o}$.

The transport equation for the water phase saturation, hyperbolic in nature,
is
\begin{equation}
  \nabla \cdot \bigl(f_{w}(S_{w})\,\mathbf{u}\bigr) + q_{w}
  = \phi\,\frac{\partial S_{w}}{\partial t},
  \label{eq:transport}
\end{equation}
where the total Darcy velocity is
$\mathbf{u}=\mathbf{u}_{w}+\mathbf{u}_{o}=-k\,\lambda_{t}\,\nabla p$, the
fractional flow of water is
\begin{equation}
  f_{w}(S_{w}) = \frac{u_{w}}{u}
  = \frac{\lambda_{w}}{\lambda_{w}+\lambda_{o}},
\end{equation}
and $q_{w}$ is the volumetric water source or sink.

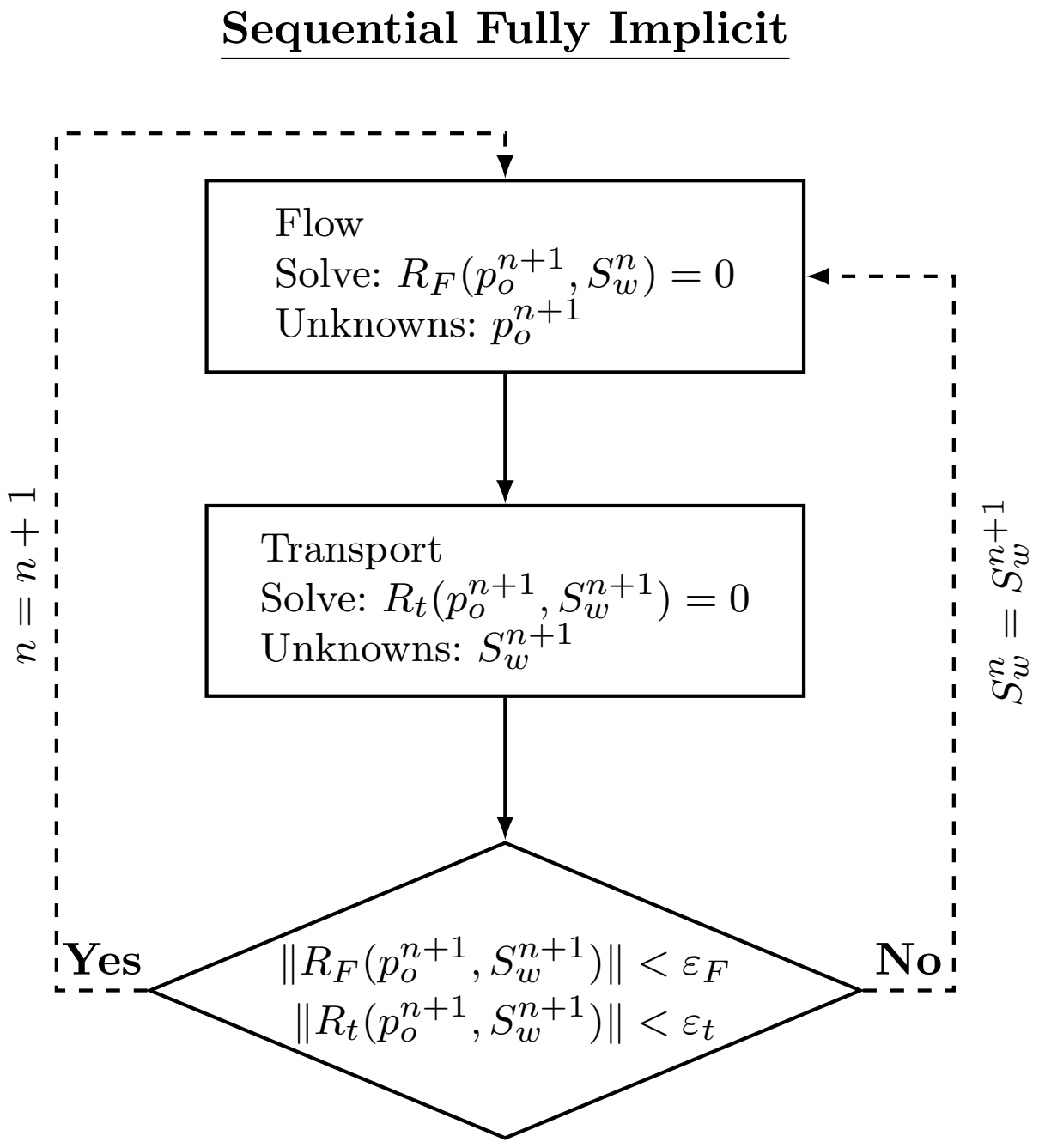
\begin{figure}[!htbp]
\centering
\begin{tikzpicture}[font=\small,>=latex,
  box/.style={draw,thick,align=left,minimum width=4.6cm,inner sep=6pt}]
  \node[font=\bfseries] at (0,1.45) {\underline{Sequential Fully Implicit}};
  \node[box] (flow) at (0,-0.4)
    {Flow\\ Solve: $R_{F}(p_{o}^{n+1},S_{w}^{n})=0$\\ Unknowns: $p_{o}^{n+1}$};
  \node[box] (trans) at (0,-2.9)
    {Transport\\ Solve: $R_{t}(p_{o}^{n+1},S_{w}^{n+1})=0$\\ Unknowns: $S_{w}^{n+1}$};
  \node[draw,thick,diamond,aspect=2.4,inner sep=0pt,align=center] (chk) at (0,-5.9)
    {$\|R_{F}(p_{o}^{n+1},S_{w}^{n+1})\|<\varepsilon_{F}$\\[2pt]
     $\|R_{t}(p_{o}^{n+1},S_{w}^{n+1})\|<\varepsilon_{t}$};
  \draw[->,thick] (flow) -- (trans);
  \draw[->,thick] (trans) -- (chk);
  \draw[->,thick,dashed] (chk.west) -- ++(-0.7,0) |- ($(flow.north)+(0,0.35)$) -- (flow.north);
  \node[font=\bfseries,above] at ($(chk.west)+(-0.35,0)$) {Yes};
  \node[rotate=90] at ($(chk.west)+(-0.95,3.2)$) {$n=n+1$};
  \draw[->,thick,dashed] (chk.east) -- ++(0.7,0) |- (flow.east);
  \node[font=\bfseries,above] at ($(chk.east)+(0.35,0)$) {No};
  \node[rotate=90] at ($(chk.east)+(1.1,3.0)$) {$S_{w}^{n}=S_{w}^{n+1}$};
\end{tikzpicture}
\caption{Sequential fully implicit (SFI) solution scheme: the Flow and
Transport equations are solved sequentially within each time step, with the
Jacobian updated after every outer iteration until convergence.}
\label{fig:sfi_scheme}
\end{figure}

Equation~\eqref{eq:pressure} computes the pressure and is referred to as the
Flow equation, while Eq.~\eqref{eq:transport} tracks
the saturation $S_{w}$ and is referred to as the Transport equation.
\label{rsp:sfi}The two equations are coupled in a sequential fully implicit (SFI) scheme~\cite{jenny2006}:
first Eq.~\eqref{eq:pressure} is solved for $p$, then
$\mathbf{u}=-k\,\lambda_{t}\nabla p$ is reconstructed and
Eq.~\eqref{eq:transport} is advanced for $S_{w}$, with the Jacobian updated
after each outer iteration to provide strong coupling between the two
subproblems, each solved with the scheme suited to its character.  The fractional flow
$f_{w}$ is evaluated at the saturation of the upstream node based on the
local flow direction---the upwind scheme---to stabilize the hyperbolic
character of the Transport equation.  \label{rsp:figone}Figure~\ref{fig:sfi_scheme} shows the
SFI solution loop.

\FloatBarrier
\subsection{EDFM Formulation}
\label{sec:edfm}

In the \edfm{} framework, fractures are represented as lower dimensional
manifolds of dimension $(n{-}1)$ embedded in the $n$-dimensional matrix domain,
and each medium is governed by its own conservation equation coupled through a
volumetric exchange flux~\cite{lee2001}.  The matrix conservation
equation for phase $\alpha$ is augmented by a matrix--fracture exchange term:
\begin{equation}
  \nabla_{m}\!\cdot\!\left(
    \frac{k_{m}\,k_{r\alpha}}{\mu_{\alpha}}\,\nabla_{m}p_{\alpha}
  \right)_{\!m}
  + \bar{q}_{\alpha} + \bar{q}_{\alpha,mf}
  = \frac{\partial}{\partial t}\!\left(\phi\,S_{\alpha}\right)_{\!m},
  \quad \Omega_{m} \subset \mathbb{R}^{n},
  \label{eq:edfm_matrix}
\end{equation}
where $\nabla_{m}$ denotes the gradient operator in the matrix domain
and $\bar{q}_{\alpha,mf}$ is the exchange flux per unit bulk volume (positive
when flowing from matrix to fracture).  The fracture conservation equation is
\begin{equation}
  \nabla_{f}\!\cdot\!\left(
    \frac{k_{f}\,k_{r\alpha}}{\mu_{\alpha}}\,\nabla_{f}p_{\alpha}
  \right)_{\!f}
  + \bar{q}_{\alpha} - \bar{q}_{\alpha,mf}
  = \frac{\partial}{\partial t}\!\left(\phi\,S_{\alpha}\right)_{\!f},
  \quad \Omega_{f} \subset \mathbb{R}^{n-1},
  \label{eq:edfm_fracture}
\end{equation}
where $\nabla_{f}$ is the $(n{-}1)$-dimensional gradient along the fracture
manifold.  The exchange term appears with opposite signs in
Eqs.~\eqref{eq:edfm_matrix}--\eqref{eq:edfm_fracture}, ensuring global mass
conservation between the two domains.  Fracture--fracture intersections are
handled through additional point source exchange terms inserted at the
intersection nodes.

\FloatBarrier
\subsection{GFDM Formulation}
\label{sec:std_gfdm}

\begin{figure}[!htbp]
\centering
\includegraphics[width=0.55\textwidth]{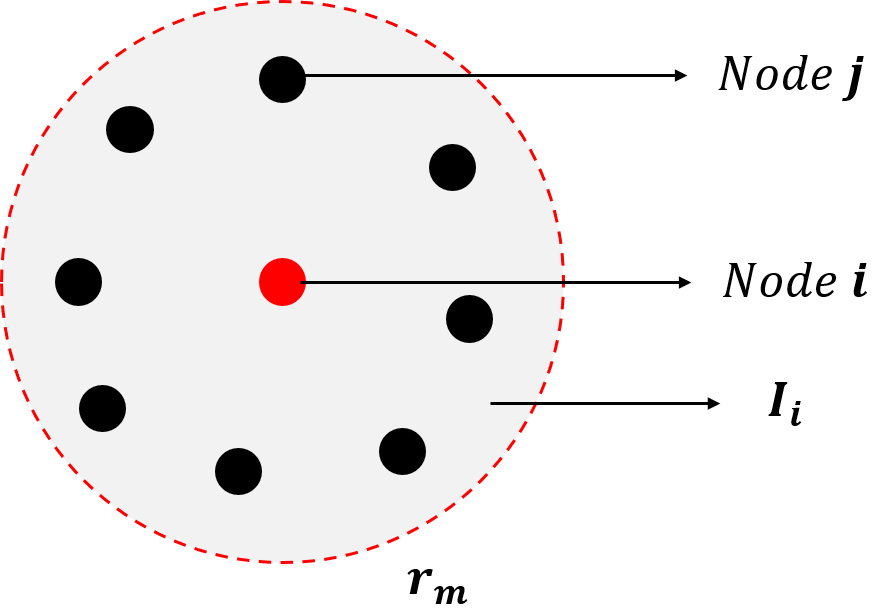}
\caption{Local support domain at node $i$: the central node (red) and its
neighbors within the influence radius $r_{m}$ (dashed).}
\label{fig:gfdm_cloud}
\end{figure}

A meshless discretization replaces the cell based connectivity of FVM with a
set of $N$ nodes $\{\mathbf{x}_{i}\}_{i=1}^{N}$ distributed over $\Omega$,
referred to collectively as the point cloud.  The \gfdm{} that
underpins this framework builds its discrete operators from a weighted least
squares Taylor fit over each local cloud~\cite{jensen1972,liszka1980,benito2001,gavete2003}.
No global mesh is
constructed; the only spatial information used is the coordinate of each node.
The domain is covered by a collection of overlapping support domains,
\begin{equation}
  \Omega = \bigcup_{i=1}^{N} B_{i}, \qquad
  B_{i} = \{\mathbf{x}\in\Omega:\ \|\mathbf{x}-\mathbf{x}_{i}\|\leq r_{m}\},
  \label{eq:cloud_cover}
\end{equation}
where $B_{i}$ is the disc (ball in three dimensions) of radius $r_{m}$ centred
at node $i$.  The nodes it contains form the influence set
\label{rsp:eqseven}$I_{i}=\{\,j:\ \|\mathbf{x}_{j}-\mathbf{x}_{i}\|\leq r_{m}\,\}$.  The influence relationship is reciprocal: if $j \in I_{i}$
then $i \in I_{j}$.  Each node $j \in I_{i}$ participates in the local
approximation at node $i$, forming a local cloud of $N_{i}$ neighbors used to
reconstruct differential operators at $\mathbf{x}_{i}$.  The radius $r_{m}$ is
chosen to include at least the minimum number of neighbors required for the
desired polynomial basis: in two dimensions, five terms are needed
($\partial_{x}$, $\partial_{y}$, $\partial_{xx}$, $\partial_{yy}$,
$\partial_{xy}$), with more than five neighbours giving an overdetermined system. The weighted coordinate matrix must additionally have full column rank, that is, $\operatorname{rank}([W_{i}]^{1/2}[X_{i}])=5$; neighbour count alone guarantees neither rank nor good conditioning (see Section~\ref{sec:fc_constraint} and Appendix~\ref{app:kkt}).
Figure~\ref{fig:gfdm_cloud} shows a representative local cloud, with the
relative position vectors $\Delta\mathbf{x}_{j}=\mathbf{x}_{j}-\mathbf{x}_{i}$
that enter the Taylor reconstruction of the operators at $\mathbf{x}_{i}$.

For a fixed central node $i$, the value of a smooth function $p$ at neighboring
node $j\in I_{i}$ is expanded in a truncated Taylor series about $\mathbf{x}_{i}$:
\begin{equation}
\begin{split}
  p_{j} ={}& p_{i}
    + \Delta x_{j}\,\frac{\partial p_{i}}{\partial x}
    + \Delta y_{j}\,\frac{\partial p_{i}}{\partial y} \\
    &+ \frac{1}{2}\!\left[
        \Delta x_{j}^{2}\,\frac{\partial^{2}p_{i}}{\partial x^{2}}
        + 2\,\Delta x_{j}\,\Delta y_{j}\,\frac{\partial^{2}p_{i}}{\partial x\partial y}
        + \Delta y_{j}^{2}\,\frac{\partial^{2}p_{i}}{\partial y^{2}}
      \right] + O(h^{3}),
\end{split}
  \label{eq:taylor}
\end{equation}
where $\Delta x_{j}=x_{j}-x_{i}$, $\Delta y_{j}=y_{j}-y_{i}$, and
$h=\|(\Delta x_{j},\Delta y_{j})\|$ is the characteristic spacing.  Writing
Eq.~\eqref{eq:taylor} for all $N_{i}$ neighbors yields the overdetermined
linear system
\begin{equation}
  [X]\{Dp\} = \{P\},
  \label{eq:taylor_system}
\end{equation}
where the coordinate difference matrix $[X]\in\mathbb{R}^{N_{i}\times 5}$, the
pressure difference vector $\{P\}\in\mathbb{R}^{N_{i}}$, and the unknown
derivative vector $\{Dp\}\in\mathbb{R}^{5}$ are
\begin{equation}
  [X] = \begin{bmatrix}
    \Delta x_{1}     & \Delta y_{1}     & \tfrac{1}{2}\Delta x_{1}^{2}
      & \tfrac{1}{2}\Delta y_{1}^{2}     & \Delta x_{1}\Delta y_{1}     \\
    \vdots           & \vdots           & \vdots
      & \vdots                           & \vdots                       \\
    \Delta x_{N_{i}} & \Delta y_{N_{i}} & \tfrac{1}{2}\Delta x_{N_{i}}^{2}
      & \tfrac{1}{2}\Delta y_{N_{i}}^{2} & \Delta x_{N_{i}}\Delta y_{N_{i}}
  \end{bmatrix},
  \label{eq:X_matrix}
\end{equation}
\begin{equation}
  \{P\} = \{p_{1}-p_{i},\;p_{2}-p_{i},\;\ldots,\;p_{N_{i}}-p_{i}\}^{T},\quad\text{and}
  \label{eq:P_vec}
\end{equation}
\begin{equation}
  \{Dp\} =
    \left\{
      \frac{\partial p_{i}}{\partial x},\;
      \frac{\partial p_{i}}{\partial y},\;
      \frac{\partial^{2}p_{i}}{\partial x^{2}},\;
      \frac{\partial^{2}p_{i}}{\partial y^{2}},\;
      \frac{\partial^{2}p_{i}}{\partial x\partial y}
    \right\}^{T},\quad\text{respectively.}
  \label{eq:Dp_vec}
\end{equation}

Since $N_{i}>5$ in general, the system is overdetermined and the optimal
derivatives are found by minimizing the weighted least squares functional
\begin{equation}
  B\bigl(\{Dp\}\bigr)
  = \bigl\|[W]^{1/2}\bigl(\{P\}-[X]\{Dp\}\bigr)\bigr\|^{2},
  \label{eq:wls}
\end{equation}
where $[W]=\mathrm{diag}(w_{1}^{2},\ldots,w_{N_{i}}^{2})\in
\mathbb{R}^{N_{i}\times N_{i}}$ is a diagonal weight matrix and each $w_{j}$
penalizes distant neighbors according to~\cite{benito2001,liszka1980}
\begin{equation}
  w_{j} = \begin{cases}
    1 - 6\!\left(\dfrac{r_{j}}{r_{m}}\right)^{\!2}
      + 8\!\left(\dfrac{r_{j}}{r_{m}}\right)^{\!3}
      - 3\!\left(\dfrac{r_{j}}{r_{m}}\right)^{\!4},
    & r_{j}\leq r_{m}, \\[8pt]
    0, & r_{j}>r_{m},
  \end{cases}
  \label{eq:weight}
\end{equation}
with $r_{j}=\|\mathbf{x}_{j}-\mathbf{x}_{i}\|$.  Setting
$\partial B/\partial\{Dp\}=\mathbf{0}$ yields the $5\times 5$ normal equations
\begin{equation}
  [A]\{Dp\} = \{b\},
  \qquad
  [A] = [X]^{T}[W][X],
  \quad
  \{b\} = [X]^{T}[W]\{P\},
  \label{eq:normal_eqs}
\end{equation}
whose solution gives the meshless operator matrix
\begin{equation}
  \{Dp\} = [M]\{P\},
  \qquad
  [M] = [A]^{-1}[X]^{T}[W] \in \mathbb{R}^{5\times N_{i}}.
  \label{eq:meshless_op}
\end{equation}
The rows of $[M]$ contain the stencil coefficients for the five derivatives at
node $i$.  Denoting the $(k,j)$ element of $[M]$ for central node $i$ as
$m_{kj}^{i}$, the explicit derivative approximations are
\begin{align}
  \frac{\partial p}{\partial x}\bigg|_{i}
    &= \sum_{j\in I_{i}} m_{1j}^{i}\,(p_{j}-p_{i}),
  \label{eq:dpx}\\
  \frac{\partial^{2}p}{\partial x^{2}}\bigg|_{i}
    &= \sum_{j\in I_{i}} m_{3j}^{i}\,(p_{j}-p_{i}),
  \label{eq:d2px}\\
  \frac{\partial^{2}p}{\partial y^{2}}\bigg|_{i}
    &= \sum_{j\in I_{i}} m_{4j}^{i}\,(p_{j}-p_{i}),
  \label{eq:d2py}
\end{align}
so that the discrete Laplacian at node $i$ is
\begin{equation}
  \Delta p\big|_{i}
  = \frac{\partial^{2}p}{\partial x^{2}}\bigg|_{i}
  + \frac{\partial^{2}p}{\partial y^{2}}\bigg|_{i}
  = \sum_{j\in I_{i}}\bigl(m_{3j}^{i}+m_{4j}^{i}\bigr)(p_{j}-p_{i}).
  \label{eq:laplacian}
\end{equation}

Substituting the \gfdm{} Laplacian approximation Eq.~\eqref{eq:laplacian}
into the pressure equation~\eqref{eq:pressure} and evaluating pointwise at
node $i$ gives the standard meshless discrete pressure equation
\begin{equation}
  \sum_{j\in I_{i}} \lambda_{t,ij}\,T_{ij}\,
  (p_{j}-p_{i}) + q_{t,i}\,V_{i} = 0,
  \label{eq:std_pressure}
\end{equation}
where, integrating the Laplacian over the control volume $V_{i}$ of node
$i$, we define the \gfdm{} transmissibility
\begin{equation}
  T_{ij} =
  k_{ij}\,V_{i}\bigl(m_{3j}^{i}+m_{4j}^{i}\bigr),
  \label{eq:gfd_trans}
\end{equation}
$k_{ij}$ is the interface harmonic mean permeability of $k_{i}$
and $k_{j}$, $\lambda_{t,ij}$ is the total mobility evaluated at the
interface, and $q_{t,i}$ is the total source or sink per unit volume at node
$i$.

Although the \gfdm{} formulation outlined above is locally consistent
and geometrically flexible, it can, and often will, violate strict local mass conservation.  This
can be seen in the asymmetry of the \gfdm{} transmissibility.  The coefficient
\begin{equation}
  T_{ij} = k_{ij}\,V_{i}\,(m_{3j}^{i}+m_{4j}^{i})
\end{equation}
is determined by the stencil at node $i$, while the reciprocal coefficient
\begin{equation}
  T_{ji} = k_{ji}\,V_{j}\,(m_{3i}^{j}+m_{4i}^{j})
\end{equation}
is determined independently by the stencil at node $j$.  Because the two
stencils are constructed from different local neighborhoods with different
weight matrices and different control volumes $V_{i}\neq V_{j}$, in general
\begin{equation}
  T_{ij} \neq T_{ji},
  \label{eq:asymmetry}
\end{equation}
so the flux from $i$ to $j$ perceived by node $i$ is not equal and opposite to
the flux from $j$ to $i$ perceived by node $j$. In transport
solutions the phase fluxes entering each node may be computed
from the same asymmetric transmissibilities, so fractional amounts of mass
appear or disappear at every interface at every time step.  These local mass
defects accumulate over time, producing errors in the saturation
field and material balance errors that grow with the number of
time steps and the severity of point cloud irregularity~\cite{suchde2017}.

It is clear that \gfdm{} enforces the PDE pointwise, without a discrete
divergence theorem.   As a consequence, the method is conservative only for
uniform, symmetric point clouds.  In order to achieve local conservation of
mass and keep track of the saturation front, information of the local
divergence operator must be provided.  For a conservation law
$\nabla\cdot\mathbf{u}=q$ with $\mathbf{u}=-\lambda\nabla p$, integrating
over any control cell $\Omega_{i}$ and applying the divergence theorem gives
the integral balance
\begin{equation}
  \int_{\partial\Omega_{i}}\lambda\,\nabla p\cdot\hat{\mathbf{n}}\,dA
  + \int_{\Omega_{i}}q\,dV = 0.
  \label{eq:integral_balance}
\end{equation}
Finite volume methods enforce a local discrete version
of~\eqref{eq:integral_balance} on each control cell, whereas \gfdm{}
satisfies only the pointwise strong form. The lack of conservation undermines the primary motivation for adopting a meshless
framework for arbitrary cloud points in different domains.  The flux-constrained formulation developed
in Section~\ref{sec:fcmeshless} directly addresses this limitation by modifying
the stencil construction to enforce local conservation as a constraint inside the weighted least squares framework at each node,
and thereby recovering the integral balance.

\FloatBarrier
\section{Flux-Constrained \gfdm{} Formulation}
\label{sec:fcmeshless}

The flux-constrained \gfdm{} (\fcgfdm{}) enforces strict local mass
conservation by augmenting the weighted least squares system at each node
with a constraint that forces the discrete divergence operator to reproduce
a prescribed finite volume flux identity over its selected influence nodes.
Unlike earlier conservative meshless schemes, which impose conservation
globally~\cite{chiu2012} or for the field of the previous time
level~\cite{suchde2017,suchde2018}, we develop a \fcgfdm{} formulation that
recovers strict local mass conservation for any pressure field on
nonsymmetric, arbitrary point clouds, for two-point and multipoint targets, under the weighted-rank and shared-flux assumptions of Section~\ref{sec:fc_constraint}.  

The framework is presented in the following four subsections.  Section~\ref{sec:dualcell} constructs a local
dual cell at each node to provide geometric information of control volumes $V_{i}$, interface areas
$A_{il}$, and normals $\hat{\mathbf{n}}_{il}$, and presented in two modes: PEBI and centroid. Unlike Finite Volume Methods, we note here that the notion of a mesh is merely for local balances and not based on a predefined global mesh; the discretization in itself remains entirely meshless. The fundamental structure of the flux conservation constraint is given in Section~\ref{sec:kkt}.
Section~\ref{sec:fc_pressure} conditions the constraint to give a \tpfa{}-like or
\mpfao{}-like flux stencil, and Section~\ref{sec:edfm_fcgfdm} presents the
formulation for fractured media via \edfm{}.

\subsection{Local Dual Cells}
\label{sec:dualcell}

The development of Local Dual Cells targets the premise that the
discretization remains valid for arbitrary and asymmetric point clouds and
requires no global remeshing.  The goal here is to generate
geometric quantities for the constraint optimization (discussed next in Section~\ref{sec:kkt}), which is robust and can also be used for adaptive/dynamic remeshing applications such as fracture propagation modeling.  A volume cell is
generated locally at each node as a combination of two dual Delaunay triangles around
its support nodes.  This tessellation can be created in two ways, in centroid
and PEBI modes, each providing a polygon, or a polyhedron in 3D, with
distinct geometric characteristics.

Starting from a support set $I_{i}$, local Delaunay triangulation is formed; the triangles incident to node
$\mathbf{x}_{i}$ identify the geometric neighbors $\mathcal{N}(i)$, and the
dual vertices of these triangles, depending on the tessellation choice, are
connected to the control cell $\Omega_{i}$ of volume $V_{i}$.

For each node $\mathbf{x}_{i}$, let $\mathcal{T}_{i}$ be the
Delaunay triangulation of the nodes $\{\mathbf{x}_{j}: j\in I_{i}\}$ of
the support domain $B_{i}$.
From $\mathcal{T}_{i}$, we keep the triangles incident to $\mathbf{x}_{i}$,
\begin{equation}
  \mathcal{T}_{i}^{*} = \bigl\{t\in\mathcal{T}_{i}:\mathbf{x}_{i}\in t\bigr\},
  \qquad r_{m} = \beta h,
  \label{eq:quality_triangles}
\end{equation}
where $r_{m}$ is the radius of support multiplied by the characteristic
spacing $h$ introduced in Section~\ref{sec:std_gfdm}, $\beta$ controls
the neighbor count, and $|I_{i}|\approx\pi\beta^{2}$.

The dual cell $\Omega_{i}$ is a polygon whose vertices are geometric
points derived from the combination of two triangles $t\in\mathcal{T}_{i}^{*}$. As mentioned before, two choices of dual cells are possible depending on the vertex construction mode:

\begin{equation}
  \mathbf{v}_{t} =
  \begin{cases}
    \mathbf{c}_{t}, & \text{PEBI / circumcenter mode,}\\[4pt]
    \bar{\mathbf{x}}_{t} = \tfrac{1}{3}
      \sum_{k\in t}\mathbf{x}_{k}, & \text{centroid (barycentric) mode,}
  \end{cases}
  \label{eq:dual_vertex}
\end{equation}
where $\mathbf{v}_{t}$ is the dual vertex contributed by triangle $t$,
$\mathbf{c}_{t}$ is its circumcenter and $\bar{\mathbf{x}}_{t}$
the centroid of triangle $t$.

\begin{figure}[!htbp]
\centering
\includegraphics[width=\textwidth]{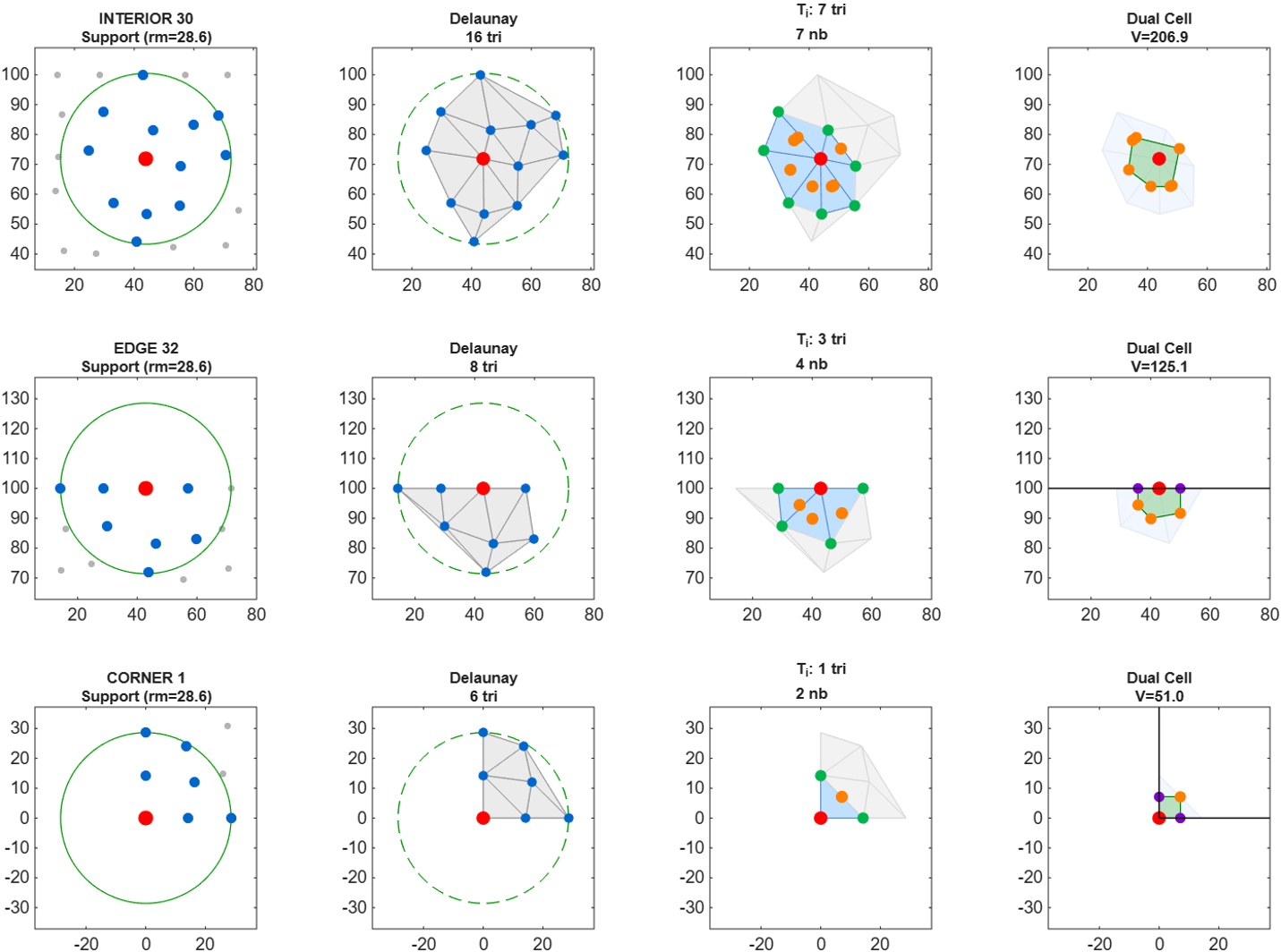}
\caption{PEBI (circumcenter) dual cell construction for interior,
edge, and corner nodes.}
\label{fig:construction_pebi}
\end{figure}

In PEBI grids, when $\mathbf{v}_{t}=\mathbf{c}_{t}$, the polygon $\Omega_{i}$
coincides with the cell of $\mathbf{x}_{i}$ in the Voronoi
diagram, i.e.\ the set of points closer to $\mathbf{x}_{i}$ than to any
other node.  The key geometric property is that the
segment $\mathbf{x}_{i}\mathbf{x}_{l}$ is perpendicular to the shared
interface $\Gamma_{il}=\Omega_{i}\cap\Omega_{l}$ on each point cloud.  This
orthogonality makes the grid suitable for TPFA flux approximations~\eqref{eq:tpfa_flux}.  Moreover, this mode is a natural choice when the point distribution is regular or slightly
irregular.  Figure~\ref{fig:construction_pebi} shows the steps to construct the dual cells
for interior, edge, and corner nodes with the circumcenter taken as the dual vertices.

\begin{figure}[!htbp]
\centering
\includegraphics[width=\textwidth]{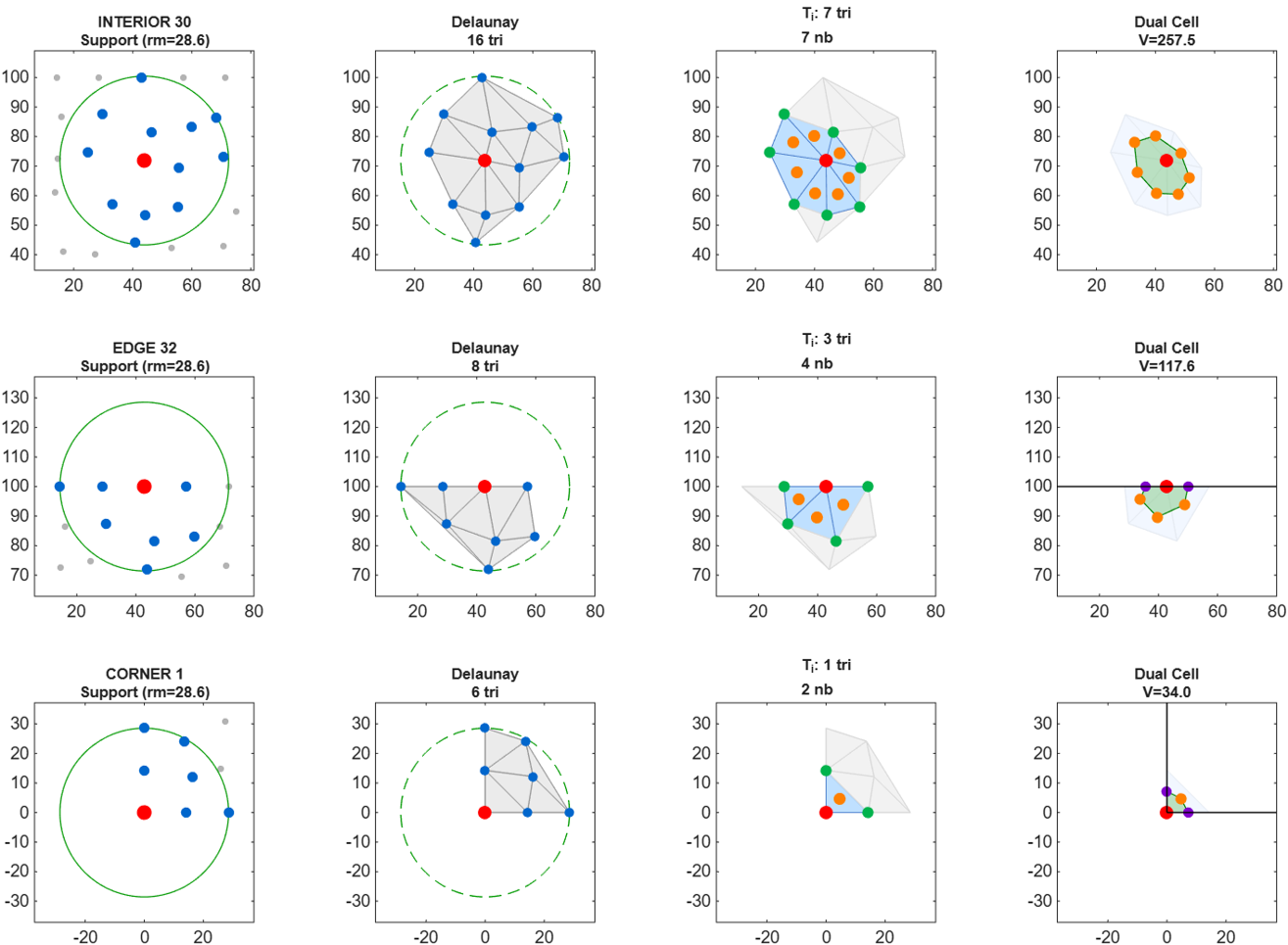}
\caption{Centroid (barycentric) dual cell construction for an interior node
(top), an edge node (middle), and a corner node (bottom).  }
\label{fig:construction_centroid}
\end{figure}

In centroid mode, also known as the barycentric method, setting $\mathbf{v}_{t}=\bar{\mathbf{x}}_{t}$ creates the polygon $\Omega_{i}$.  This choice guarantees that the dual cell is
always a convex polygon, independent of the point cloud regularity.
The centroid mode creates a robust cell on highly irregular clouds or near sharp domain boundaries where circumcenters may fall outside the domain.  For this case,
the \tpfa{} is no longer valid and an \mpfao{} method is sought instead.  Figure~\ref{fig:construction_centroid}
shows the construction of dual cells for interior, edge, and corner nodes with the centroid taken as the dual vertices. 

Each node builds its own dual cell on its own support, so the interface
$\Gamma_{il}$ between two cells, with area $A_{il}$ and outward normal
$\hat{\mathbf{n}}_{il}$, is defined twice, once from node $i$ and once from
node $l$, and the two definitions may not coincide.  The discrepancy between these node local interface definitions is quantified
by the nonstitch error~\cite{suchde2018}
\begin{equation}
  \varepsilon_{\mathrm{mesh}}
  = \frac{\displaystyle\sum_{i}\sum_{l\in\mathcal{N}(i)}
      \bigl\|\hat{\mathbf{n}}_{il}A_{il}
        + \hat{\mathbf{n}}_{li}A_{li}\bigr\|}{2\displaystyle\sum_{i} V_{i}},
  \label{eq:eps_mesh}
\end{equation}
which is zero for a global tessellation and can be positive for local dual
cells, where
$\hat{\mathbf{n}}_{li}=\mathbf{0}$ and $A_{li}=0$ whenever
$i\notin\mathcal{N}(l)$.  Because each dual cell is built locally on its own
support domain rather than from a global mesh, adjacent cells need not stitch
into a consistent global tiling.  On a global tessellation
$\hat{\mathbf{n}}_{il}A_{il}=-\hat{\mathbf{n}}_{li}A_{li}$ for every pair, so
the interface contributions cancel and $\varepsilon_{\mathrm{mesh}}=0$,
whereas small supports with too few neighbors may yield nonsymmetric adjacent
cells ($A_{il}\neq A_{li}$ or $\hat{\mathbf{n}}_{il}\neq-\hat{\mathbf{n}}_{li}$)
and $\varepsilon_{\mathrm{mesh}}>0$.  For compatible local triangulations, enlarging the support radius can restore the stitching and drive
$\varepsilon_{\mathrm{mesh}}$ toward zero~\cite{suchde2018}.  A larger support
radius can therefore be beneficial for the stitching.

\begin{figure}[!htbp]
\centering
\includegraphics[width=\textwidth]{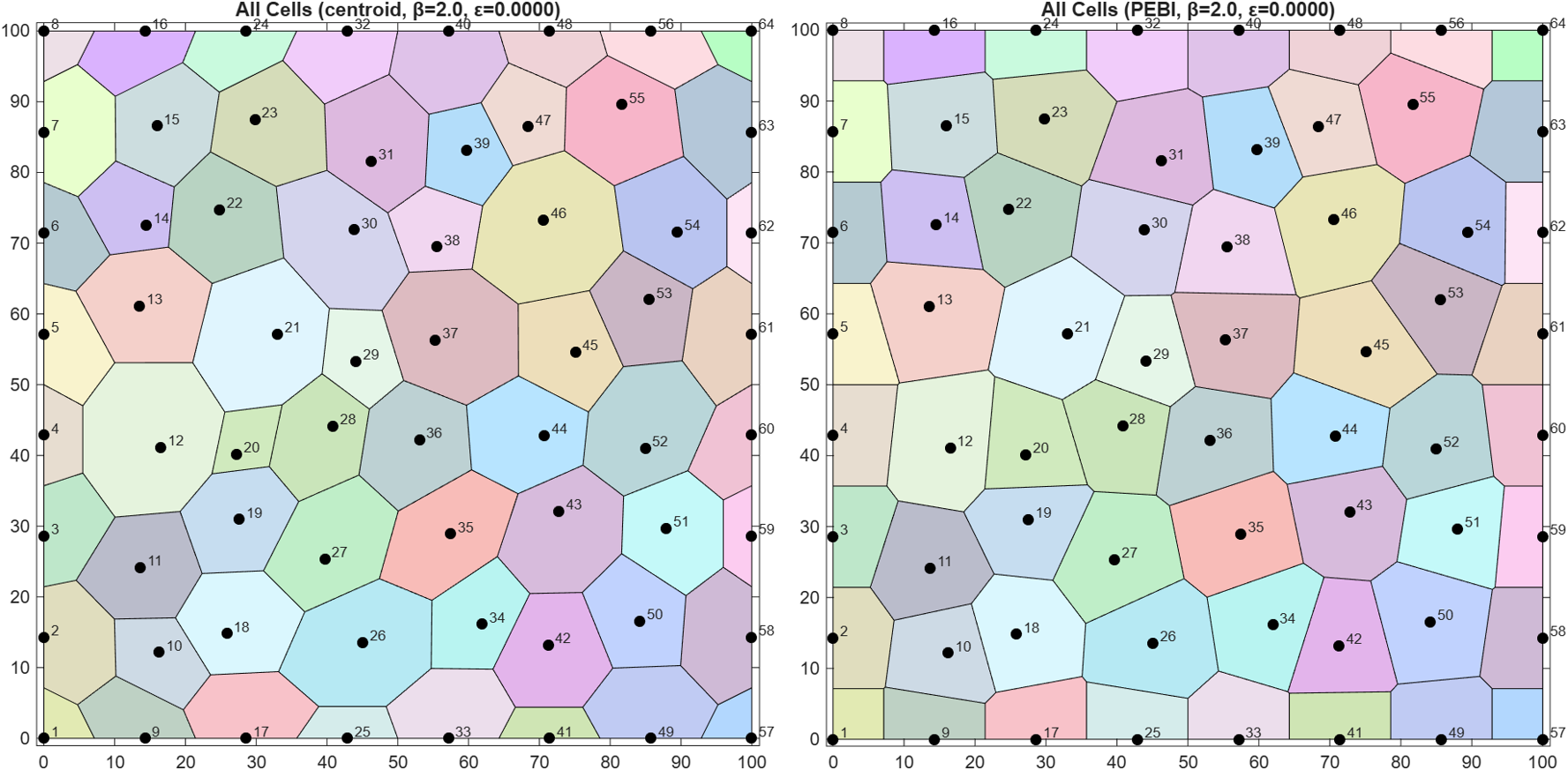}
\caption{Dual cell tessellation of the full domain for a regular point cloud
($\beta=2.0$, $\varepsilon=0$): centroid mode (left) and PEBI mode (right).
The centroidal cells are compact and convex, whereas the PEBI cells recover the
orthogonal Voronoi partition.}
\label{fig:allcells}
\end{figure}

Figure~\ref{fig:allcells} contrasts the resulting tessellations over the
full domain in the two modes.  Both partitions are built from the same node
set and differ only in the dual vertex rule, the PEBI interfaces lying
orthogonal to the internode segments while the centroidal cells remain well
defined for any triangle shape.

\FloatBarrier
\subsection{Flux Conservation Constraint}
\label{sec:fc_constraint}\label{sec:kkt}

Building on the standard \gfdm{} operators established in
Section~\ref{sec:std_gfdm}, we now develop the \fcgfdm{} equations.
Starting from the elliptic pressure equation~\eqref{eq:pressure},
we integrate over the control volume $\Omega_{i}$ of node $i$ and apply the
divergence theorem~\eqref{eq:integral_balance} to the flux part, discretizing
the surface integral as a sum of fluxes across the dual cell interfaces.  This
yields the control volume balance
\begin{equation}
  V_{i}\,\partial_{i}^{D}p
  = \sum_{l\in\mathcal{N}(i)} F_{il}(\lambda_{t},p),
  \label{eq:cv_balance}
\end{equation}
where $V_{i}$ is the volume of the dual cell $\Omega_{i}$, $\partial_{i}^{D}p$
the discrete divergence at node $i$,
$\mathcal{N}(i)$ the geometric neighbors of node $i$, and $F_{il}$ the flux
across the dual interface $\Gamma_{il}$.  \label{rsp:flux}As
in~\cite{suchde2017,suchde2018}, the flux uses the geometric information of the
local dual cells.  The geometric mismatch $\varepsilon_{\mathrm{mesh}}$,
Eq.~\eqref{eq:eps_mesh}, is required to be numerically close to zero, which
the support radius controls; exact cancellation additionally requires that both cells define the same
shared face, $A_{il}=A_{li}$, and are subject to flux continuity at this face.  The Darcy
fluxes from each side to $\Gamma_{il}$ are
\begin{equation}
  F_{il} = \lambda_{t,il}\,A_{il}\,k_{i}\,\frac{p_{\Gamma}-p_{i}}{d_{i}},
  \qquad
  F_{li} = \lambda_{t,il}\,A_{il}\,k_{l}\,\frac{p_{\Gamma}-p_{l}}{d_{l}},
  \qquad
  F_{il}+F_{li} = 0,
  \label{eq:flux_continuity}
\end{equation}
where $p_{\Gamma}$ is the face pressure.  Both cells use the same shared
face; in consequence, Eq.~\eqref{eq:flux_continuity} yields local mass
conservation.  Moreover, it eliminates the face pressure $p_{\Gamma}$;
therefore, the flux with the harmonic average
of geometric and physical factors is
\begin{equation}
  F_{il}(\lambda_{t},p) = \lambda_{t,il}\,
    \frac{A_{il}}{d_{i}/k_{i}+d_{l}/k_{l}}\,(p_{l}-p_{i}),
  \label{eq:tpfa_flux}
\end{equation}
where $A_{il}$ is the area of the face $\Gamma_{il}$ shared by the two
cells, $\hat{\mathbf{n}}_{il}$ its unit
normal, in line with $\mathbf{x}_{l}-\mathbf{x}_{i}$ (orthogonality), $k_{i}$
the permeability of node $i$ along $\hat{\mathbf{n}}_{il}$, and $d_{i}$,
$d_{l}$ the distances from $\mathbf{x}_{i}$ and $\mathbf{x}_{l}$ to
$\Gamma_{il}$.  Note that these geometric and physical factors form the
equivalent of the transmissibility in finite volume methods, while using the
geometric information provided by the local dual cells.  \label{rsp:facebyface}Unlike~\cite{suchde2017,suchde2018}, where the whole flux of the cell enters the stencil as one balance for a known field, Eq.~\eqref{eq:fc_req} is imposed coefficient by coefficient for every pressure field.
The total mobility $\lambda_{t}$ of Section~\ref{sec:models} is
evaluated at the upstream node, as the fractional flow.

\label{rsp:eqthreethree}The flux-constrained operator replaces the unconstrained \gfdm{} divergence
stencil of Eq.~\eqref{eq:laplacian} by coefficients that approximate the
discrete divergence at node $i$ while enforcing conservation.  For each
node $j$ of the stencil $\mathcal{S}(i)$, the nodes whose pressures enter the
fluxes of node $i$, $\mathcal{N}(i)\cup\{i\}$ for the two-point flux, the column $\mathbf{m}_{j}^{i}$ of the
operator defines the divergence coefficient
\begin{equation}
  m_{ij}^{\mathrm{FC}} = \mathbf{c}^{T}\mathbf{m}_{j}^{i},
  \label{eq:div_coef}
\end{equation}
where $\mathbf{c}$ is the direction of the divergence operator,
$\mathbf{c}^{\tpfa{}}=[0,0,1,1,0]^{T}$ for the Laplacian.  These coefficients
satisfy two requirements:
(i)~flux conservation, for any pressure field $p$,
\begin{equation}
  \sum_{j\in\mathcal{S}(i)} m_{ij}^{\mathrm{FC}}\,p_{j}
  = \frac{1}{V_{i}}\sum_{l\in\mathcal{N}(i)} F_{il}(p),
  \label{eq:fc_req}
\end{equation}
where $F_{il}(p)$ is the flux of Eq.~\eqref{eq:tpfa_flux} without the
mobility, which is not part of the target and multiplies the face fluxes in
Eq.~\eqref{eq:fc_flux}; and
(ii)~consistency, in the weighted least squares sense of the \gfdm{}: each
column minimizes the weighted Taylor residual,
\begin{equation}
  \min_{\mathbf{m}_{j}^{i}}\;\tfrac{1}{2}
  \bigl\|[W_{i}]^{1/2}\bigl([X_{i}]\,\mathbf{m}_{j}^{i}-\mathbf{e}_{j}\bigr)\bigr\|^{2},
  \label{eq:fc_min}
\end{equation}
where $[W_{i}]$ and $[X_{i}]$ are the weight and coordinate difference matrices of the
\gfdm{} reconstruction, Eqs.~\eqref{eq:wls} and~\eqref{eq:X_matrix}, and
$\mathbf{e}_{j}$ the $j$-th basis vector of $\mathbb{R}^{N_{i}}$.  Without
constraint, the minimizer of Eq.~\eqref{eq:fc_min} is column $j$ of the
\gfdm{} operator.

\label{rsp:eqcflux}Substituting Eq.~\eqref{eq:tpfa_flux} into Eq.~\eqref{eq:fc_req} gives
\begin{equation}
  C_{\mathrm{flux}}(j) =
  \begin{cases}
    \displaystyle+\frac{1}{V_{i}}\,\frac{A_{ij}}{d_{i}/k_{i}+d_{j}/k_{j}}
    & j\in\mathcal{N}(i),\\[10pt]
    \displaystyle-\frac{1}{V_{i}}\sum_{l\in\mathcal{N}(i)}\frac{A_{il}}{d_{i}/k_{i}+d_{l}/k_{l}}
    & j=i,\\[6pt]
    0 & \text{otherwise,}
  \end{cases}
  \label{eq:Cflux}
\end{equation}
where $C_{\mathrm{flux}}(j)$ is the two-point flux coefficient that the
\tpfa{} approximation prescribes for neighbor $j$; it is the \tpfa{}
realization of the general constraint target $g_{j}$ introduced below.
Since Eq.~\eqref{eq:fc_req} holds for any pressure field, it is satisfied
if and only if $m_{ij}^{\mathrm{FC}}=C_{\mathrm{flux}}(j)$ for all $j$.

The flux conservation constraint~\eqref{eq:fc_req} is encoded as a linear
condition on the operator matrix,
\begin{equation}
  \mathbf{c}^{T}[M_{i}^{\,\mathrm{FC}}] = \mathbf{g}_{j}^{T},
  \label{eq:fc_constraint}
\end{equation}
where $[M_{i}^{\,\mathrm{FC}}]\in\mathbb{R}^{5\times N_{i}}$ is the constrained meshless
operator matrix, $\mathbf{c}\in\mathbb{R}^{5}$ the direction of
Eq.~\eqref{eq:div_coef}, and
$\mathbf{g}_{j}=(g_{1},\dots,g_{N_{i}})^{T}$ the prescribed finite volume
target, scheme independent in that each flux variant supplies its own entries
$g_{j}$.  In the two-point case, $g_{j}=C_{\mathrm{flux}}(j)$ of
Eq.~\eqref{eq:Cflux} and is a per-face flux coefficient with the Laplacian
direction $\mathbf{c}^{\tpfa{}}=[0,0,1,1,0]^{T}$; in the multipoint case,
$g_{j}=g_{j}^{\mpfao{}}$ and is an assembled target
over the support $\mathcal{S}(i)$, with full tensor direction
$\mathbf{c}^{\mpfao{}}$ given in Section~\ref{sec:fc_pressure}.  We thus reserve
$C_{\mathrm{flux}}$ for the \tpfa{} face flux and $g_{j}$ for the general
target.

Now, the minimization problem of Eq.~\eqref{eq:fc_min}  is solved by the first order KKT conditions~\cite{karush1939,kuhn1951}, which apply a
Lagrange multiplier for the flux constraint to the weighted least squares
system,
\begin{equation}
  \underbrace{%
  \begin{bmatrix}
    [A_{i}]              & \mathbf{c} \\
    \mathbf{c}^{T} & 0
  \end{bmatrix}}_{\displaystyle[\mathrm{KKT}_{i}]}
  \begin{pmatrix} \mathbf{m}_{j}^{i} \\ \mu_{j} \end{pmatrix}
  =
  \begin{pmatrix} [X_{i}]^{T}[W_{i}]\mathbf{e}_{j} \\ g_{j} \end{pmatrix},
  \label{eq:kkt}
\end{equation}
where $[\mathrm{KKT}_{i}]\in\mathbb{R}^{6\times6}$ is the KKT matrix,
$[A_{i}]=[X_{i}]^{T}[W_{i}][X_{i}]\in\mathbb{R}^{5\times5}$
is the weighted matrix of Eq.~\eqref{eq:normal_eqs}, assembled from the
coordinate difference matrix~\eqref{eq:X_matrix} and the weights~\eqref{eq:weight},
$\mathbf{m}_{j}^{i}\in\mathbb{R}^{5}$ is the $j$-th column of the operator (the
derivative coefficients tied to neighbor $j$), $\mathbf{e}_{j}$ is the $j$-th
 basis vector of $\mathbb{R}^{N_{i}}$, $g_{j}$ is the corresponding entry
of $\mathbf{g}_{j}$, and $\mu_{j}$ is the  Lagrange multiplier enforcing the
flux balance.

\label{rsp:rank}We assume $\operatorname{rank}([W_{i}]^{1/2}[X_{i}])=5$. Then $[A_{i}]$ is symmetric positive definite, since
\[
  \mathbf{z}^{T}[A_{i}]\mathbf{z}=\bigl\|[W_{i}]^{1/2}[X_{i}]\mathbf{z}\bigr\|^{2}>0\qquad(\mathbf{z}\neq\mathbf{0}).
\]
Equivalently, the rows associated with strictly positive weights must span $\mathbb{R}^{5}$. Points at $r_{j}=r_{m}$ have zero weight in Eq.~\eqref{eq:weight} and do not contribute to this rank. This is the boundary of the support disc, not the physical boundary of the domain; the rank condition must also hold on one-sided boundary supports. We also assume a nonzero constraint direction $\mathbf{c}\neq\mathbf{0}$, as holds for the stated two-point direction. Rank alone does not ensure good conditioning; Appendix~\ref{app:kkt} defines the scaled matrices used to assess conditioning.

\label{rsp:sharedflux}For local flux conservation, the target must additionally use a single shared flux at every internal interface, inserted with opposite signs in the two adjacent balances, for every pressure field. Both cells must use the same interface geometry and face mobility. For the two-point target, this requires $V_{i}C^{,i}_{\mathrm{flux}}(j)=V_{j}C^{,j}_{\mathrm{flux}}(i)$ for $i\neq j$, with the superscript identifying the cell in Eq.~\eqref{eq:Cflux}. For the multipoint target, cancellation must hold for the complete face flux before assembly. These are the shared-flux assumptions used here.

Appendix~\ref{app:kkt} eliminates the Lagrange multiplier and gives the flux-constrained meshless operator
\begin{equation}
  \mathbf{m}_{j}^{i,\mathrm{FC}}
  = \underbrace{[M_{i}]\mathbf{e}_{j}}_{\text{unconstrained}}
  - \underbrace{\frac{1}{\gamma_{i}}\,
    [A_{i}]^{-1}\mathbf{c}\,
    \bigl(\mathbf{c}^{T}[M_{i}]\mathbf{e}_{j}-g_{j}\bigr)}_{
    \text{FC constraint correction}}
  \label{eq:fc_operator},
\end{equation}
where $[M_{i}]=[A_{i}]^{-1}[X_{i}]^{T}[W_{i}]$ is the unconstrained
\gfdm{} operator $[M]$ of Eq.~\eqref{eq:meshless_op} at node $i$, and
$\gamma_{i}=\mathbf{c}^{T}[A_{i}]^{-1}\mathbf{c}>0$, because $[A_{i}]^{-1}$ is symmetric positive definite and $\mathbf{c}\neq\mathbf{0}$. The Schur complement of the upper-left block $[A_{i}]$ in $[\mathrm{KKT}_{i}]$ is therefore the scalar
\[
  0-\mathbf{c}^{T}[A_{i}]^{-1}\mathbf{c}=-\gamma_{i}<0.
\]
Solving~\eqref{eq:kkt} for all $j$
simultaneously assembles the flux-constrained meshless operator matrix as
\begin{equation}
  [M_{i}^{\,\mathrm{FC}}]=\bigl[\mathbf{m}_{1}^{i,\mathrm{FC}}\ \cdots\ \mathbf{m}_{N_{i}}^{i,\mathrm{FC}}\bigr] \in \mathbb{R}^{5\times N_{i}},
  \label{eq:Mfc}
\end{equation}
whose $(k,j)$ entry is $m_{kj}^{i,\mathrm{FC}}$.  The saddle-point matrix is symmetric indefinite. The block determinant identity gives
\[
  \det[\mathrm{KKT}_{i}]=\det[A_{i}]\,\bigl(0-\mathbf{c}^{T}[A_{i}]^{-1}\mathbf{c}\bigr)=-\gamma_{i}\det[A_{i}]\neq0 .
\]
Hence $[\mathrm{KKT}_{i}]$ is invertible. For each fixed node $i$ and column $j$, Eq.~\eqref{eq:kkt} therefore admits a solution $(\mathbf{m}_{j}^{i},\mu_{j})\in\mathbb{R}^{5}\times\mathbb{R}$. To verify uniqueness explicitly, let $(\mathbf{z},\eta)$ be the difference between two solutions. Then
\[
  [A_{i}]\mathbf{z}+\mathbf{c}\,\eta=\mathbf{0},\qquad \mathbf{c}^{T}\mathbf{z}=0 .
\]
Multiplying the first equation by $\mathbf{z}^{T}$ yields $\mathbf{z}^{T}[A_{i}]\mathbf{z}=0$. Positive definiteness of $[A_{i}]$ implies $\mathbf{z}=\mathbf{0}$; the first equation then gives $\eta=0$, since $\mathbf{c}\neq\mathbf{0}$. Thus the solution pair $(\mathbf{m}_{j}^{i},\mu_{j})$ is unique.  \label{rsp:kktcons}Since the constraint fixes the divergence coefficients, the
divergence is that of the target, with its truncation error: a monomial is
reproduced if and only if the target reproduces it. Building the operator
costs the \gfdm{} fit plus one correction, in addition to constructing the flux target; these calculations are performed once for fixed geometry and absolute permeability.  Both methods compute the
fluxes with geometric information from the local dual
cells. In~\cite{suchde2017,suchde2018}, for the local formulation, the flux condition also involves the
field at the previous time level, so the stencil is recomputed at every time
step and for each conserved field. Here, the constraint involves only this
geometric information and the permeability: the operator is built once, and
Eq.~\eqref{eq:fc_req} holds for any pressure field. Specifically, the diffusion constraint in~\cite{suchde2018} matches the numerical flux balance for the known field $\phi^{(n)}$; it does not in general ensure the corresponding balance for the implicit solution $\phi^{(n+1)}$. The Lagrangian movement additionally changes the geometry. Here, the canonical data vectors $\mathbf{e}_{j}$ in Eq.~\eqref{eq:fc_min} construct every operator column without using a computed pressure or saturation field. Lagrange multipliers and inverse-matrix formulas in~\cite{suchde2018} correct gradient coefficients towards a normal-derivative target and construct conservative operators through a globally coupled system. The distinction, here, from that local formulation lies in the prescribed, field-independent coefficient constraint requiring no global coupling.  

\FloatBarrier
\subsection{FC-GFDM Flux variants}
\label{sec:fc_pressure}

The two-point flux approximation of Eq.~\eqref{eq:tpfa_flux} is not generally consistent when the
permeability is a full tensor or the dual interfaces turn nonorthogonal, as
they do on centroidal dual cells.  PEBI dual cells keep each face normal
in line with its edge, so that the two-point flux is consistent for an
isotropic permeability; this orthogonality is retained on irregular Voronoi clouds. Centroidal faces can be nonorthogonal, whereas nonmatching local cells can violate shared-face cancellation.  Strictly speaking, \tpfa{} is only valid when the co-normal
$\boldsymbol{K}\hat{\mathbf{n}}_{il}$ is parallel to the internode line
$\hat{\mathbf{e}}_{il}$, $|\boldsymbol{K}\hat{\mathbf{n}}_{il}\times\hat{\mathbf{e}}_{il}|=0$.  Multipoint flux approximation methods
restore consistency through a vertex interaction region: they reconstruct the
pressure gradient from surrounding cell pressures and enforce flux
continuity at each subinterface. As a result, the internode flux becomes a multipoint
expression that captures the transverse contribution and keeps the
transmissibility terms consistent for full permeability
tensors and nonorthogonal grids ~\cite{aavatsmark2002,edwards1998}.

\begin{figure}[!htbp]
\centering
\begin{tikzpicture}[scale=1.0]
  \definecolor{cellblue}{RGB}{44,95,138}
  \definecolor{midgreen}{RGB}{26,107,82}
  \definecolor{vertexred}{RGB}{180,70,34}
  \definecolor{subifacered}{RGB}{138,58,44}
  \definecolor{regionorange}{RGB}{180,70,34}

  \useasboundingbox (-3.5,-5.2) rectangle (3.5,3.5);

  \draw[gray!35, line width=0.6pt] (-3,-3) -- (-3,3);
  \draw[gray!35, line width=0.6pt] ( 3,-3) -- ( 3,3);
  \draw[gray!35, line width=0.6pt] (-3,-3) -- (3,-3);
  \draw[gray!35, line width=0.6pt] (-3, 3) -- (3, 3);
  \draw[gray!35, line width=0.6pt] ( 0,-3) -- (0, 3);
  \draw[gray!35, line width=0.6pt] (-3, 0) -- (3, 0);

  \fill[cellblue!12] (-1.5,1.5) -- (0,3) -- (-3,0) -- cycle;
  \fill[orange!10]   ( 1.5,1.5) -- (0,3) -- ( 3,0) -- cycle;
  \fill[cellblue!12] ( 1.5,-1.5)-- (3,0) -- ( 0,-3)-- cycle;
  \fill[orange!10]   (-1.5,-1.5)-- (0,-3)-- (-3,0) -- cycle;

  \draw[regionorange, dashed, line width=1.2pt]
    (-1.5,1.5) -- (0,3) -- (1.5,1.5) -- (1.5,-1.5) -- (0,-3) -- (-1.5,-1.5) -- cycle;

  \draw[regionorange, dashed, line width=0.8pt] (-1.5,1.5) -- (-3,0);
  \draw[regionorange, dashed, line width=0.8pt] ( 1.5,1.5) -- ( 3,0);
  \draw[regionorange, dashed, line width=0.8pt] ( 1.5,-1.5)-- ( 3,0);
  \draw[regionorange, dashed, line width=0.8pt] (-1.5,-1.5)-- (-3,0);
  \draw[regionorange, dashed, line width=0.8pt] ( 1.5,1.5) -- (0,3);
  \draw[regionorange, dashed, line width=0.8pt] (-1.5,1.5) -- (0,3);
  \draw[regionorange, dashed, line width=0.8pt] ( 1.5,-1.5)-- (0,-3);
  \draw[regionorange, dashed, line width=0.8pt] (-1.5,-1.5)-- (0,-3);

  \draw[subifacered, line width=2.2pt] (0,0) -- (0, 3);
  \draw[subifacered, line width=2.2pt] (0,0) -- (3, 0);
  \draw[subifacered, line width=2.2pt] (0,0) -- (0,-3);
  \draw[subifacered, line width=2.2pt] (0,0) -- (-3,0);

  \fill[cellblue] (-1.5, 1.5) circle (3.5pt);
  \fill[cellblue] ( 1.5, 1.5) circle (3.5pt);
  \fill[cellblue] ( 1.5,-1.5) circle (3.5pt);
  \fill[cellblue] (-1.5,-1.5) circle (3.5pt);

  \fill[midgreen] (0, 3) circle (2.8pt);
  \fill[midgreen] (3, 0) circle (2.8pt);
  \fill[midgreen] (0,-3) circle (2.8pt);
  \fill[midgreen] (-3,0) circle (2.8pt);

  \fill[vertexred] (0,0) circle (4pt);
  \draw[white,  line width=1.2pt] (0,0) circle (4pt);
  \fill[vertexred] (0,0) circle (4pt);

  \node[cellblue,  font=\bfseries\small, left]  at (-1.6, 1.7) {$\mathbf{x}_1,\,p_1$};
  \node[cellblue,  font=\bfseries\small, right] at ( 1.6, 1.7) {$\mathbf{x}_2,\,p_2$};
  \node[cellblue,  font=\bfseries\small, right] at ( 1.6,-1.4) {$\mathbf{x}_3,\,p_3$};
  \node[cellblue,  font=\bfseries\small, left]  at (-1.6,-1.4) {$\mathbf{x}_4,\,p_4$};

  \node[gray!60!black, font=\small\bfseries] at (-0.85, 1.7) {$\triangle_1$};
  \node[gray!60!black, font=\small\bfseries] at ( 0.85, 1.7) {$\triangle_2$};
  \node[gray!60!black, font=\small\bfseries] at ( 0.85,-1.7) {$\triangle_3$};
  \node[gray!60!black, font=\small\bfseries] at (-0.85,-1.7) {$\triangle_4$};

  \node[midgreen, font=\bfseries\small, above] at (0, 3.05)  {$A$};
  \node[midgreen, font=\bfseries\small, right] at (3.05, 0)  {$B$};
  \node[midgreen, font=\bfseries\small, below] at (0,-3.05)  {$C$};
  \node[midgreen, font=\bfseries\small, left]  at (-3.05,0)  {$D$};

  \node[subifacered, font=\small\bfseries, right] at ( 0.12, 2.35) {$OA$};
  \node[subifacered, font=\small\bfseries, above] at ( 2.10, 0.10) {$OB$};
  \node[subifacered, font=\small\bfseries, right] at ( 0.12,-2.35) {$OC$};
  \node[subifacered, font=\small\bfseries, above] at (-2.10, 0.10) {$OD$};

  \node[vertexred, font=\bfseries, right] at (0.18,-0.30) {$O$};

  \node[gray!55, font=\small] at (-2.2, 2.4) {$\mathbf{K}_1$};
  \node[gray!55, font=\small] at ( 2.2, 2.4) {$\mathbf{K}_2$};
  \node[gray!55, font=\small] at ( 2.2,-2.4) {$\mathbf{K}_3$};
  \node[gray!55, font=\small] at (-2.2,-2.4) {$\mathbf{K}_4$};

  \begin{scope}[shift={(-3.0,-3.95)}]
    \fill[cellblue] (0,0) circle (3pt);
    \node[right, font=\scriptsize] at (0.20,0)
      {Cell center $p_k$ (primary unknown)};
    \fill[midgreen] (0,-0.5) circle (2.5pt);
    \node[right, font=\scriptsize] at (0.20,-0.5)
      {Face midpoint $p_A,\ldots,p_D$ (auxiliary)};
    \fill[vertexred] (0,-1.0) circle (3pt);
    \node[right, font=\scriptsize] at (0.20,-1.0)
      {Interaction vertex $O$};
  \end{scope}
\end{tikzpicture}
\caption{Interaction region around vertex $O$.  Subregions
$\triangle_{1}$--$\triangle_{4}$ connect each cell centre to
its two adjacent face midpoints.  Subinterfaces $OA$--$OD$ (solid)
carry the local fluxes; the dashed boundary outlines the full
interaction region.}
\label{fig:interaction_region}
\end{figure}
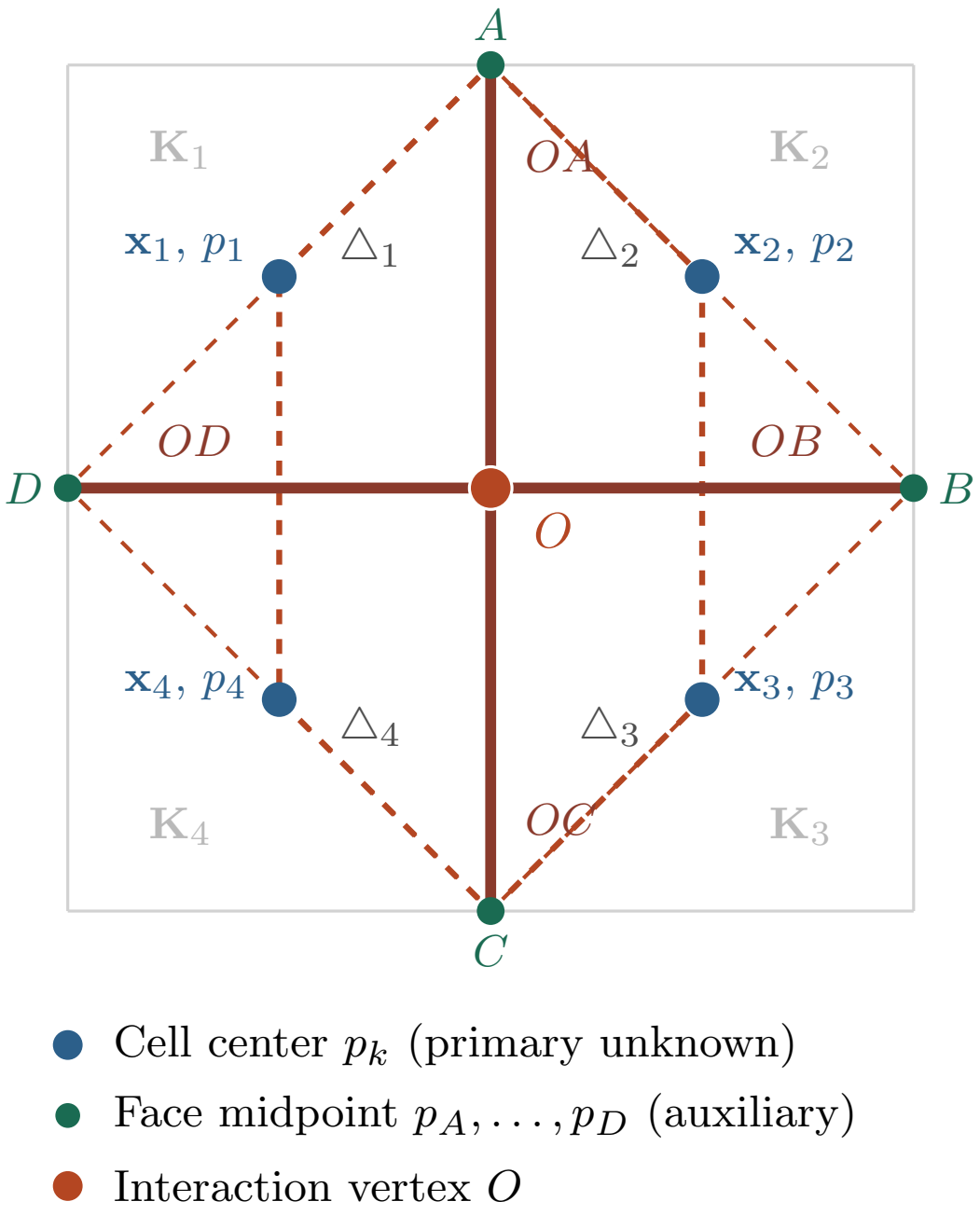

Here, we adopt the \mpfao{} method.  Around each vertex $O$
\label{rsp:mpfacells}shared by four cells, $k=1,\dots,4$ (ordered
counterclockwise), the interaction region is formed by connecting each
cell centre $\mathbf{x}_{k}$ to the midpoints $A,B,C,D$ of the faces of
cell $k$ incident to $O$.  This produces four triangular
subregions $\triangle_{1}=(\mathbf{x}_{1},A,D)$,
$\triangle_{2}=(\mathbf{x}_{2},A,B)$, $\triangle_{3}=(\mathbf{x}_{3},B,C)$,
$\triangle_{4}=(\mathbf{x}_{4},C,D)$ and four subinterfaces $OA,OB,OC,OD$
through which the local fluxes are computed, as shown in
Fig.~\ref{fig:interaction_region}.  \label{rsp:ncells}The figure shows four cells, as
on quadrilateral grids; with $n$ cells around $O$ the construction is the
same, with $n$ subregions and $n$ subinterfaces~\cite{aavatsmark2002}.

Inside subregion $\triangle_{1}$ the pressure is assumed linear,
giving a constant gradient
\begin{equation}
  \nabla p\big|_{\triangle_{1}}
  = \frac{1}{2|\triangle_{1}|}
    \bigl[\boldsymbol{\nu}_{1,A}(p_{A}-p_{1})
        + \boldsymbol{\nu}_{1,D}(p_{D}-p_{1})\bigr],
  \label{eq:subregion_gradient}
\end{equation}
where $|\triangle_{1}|$ is the area of subregion $\triangle_{1}$, $p_{1}$ the
pressure at cell centre $\mathbf{x}_{1}$, $p_{A}$ and $p_{D}$ the auxiliary
midpoint pressures of Fig.~\ref{fig:interaction_region} bounding $\triangle_{1}$,
and $\boldsymbol{\nu}_{k,m}$ the inward normal of $\triangle_{k}$
to the edge opposite vertex $m$, with magnitude equal to the edge
length.  Through these inward normals and the auxiliary midpoint
pressures, the reconstruction retains the transverse component of the
gradient that the two-point stencil ignores.  The flux through subinterface
$OA$ from the $\triangle_{1}$ side is
\begin{equation}
  f_{A}^{(1)} = -\mathbf{n}_{A}^{T}\,\boldsymbol{K}_{1}\,
    \nabla p\big|_{\triangle_{1}}
  = \omega_{A,1,A}\,(p_{A}-p_{1}) + \omega_{A,1,D}\,(p_{D}-p_{1}),
\end{equation}
where the transmissibility building block is~\cite{aavatsmark2002}
\begin{equation}
  \omega_{\alpha,k,m}
  = -\frac{\mathbf{n}_{\alpha}^{T}\,\boldsymbol{K}_{k}\,
    \boldsymbol{\nu}_{k,m}}{2|\triangle_{k}|},
  \label{eq:omega}
\end{equation}
with $\mathbf{n}_{\alpha}$ the outward normal to subinterface
$\alpha$ and $\boldsymbol{K}_{k}$ the permeability tensor of cell
$k$.  Imposing flux continuity at each subinterface yields four
equations in the auxiliary pressures
$\bar{\mathbf{p}}=(p_{A},p_{B},p_{C},p_{D})^{T}$ and collected as
\begin{equation}
  \mathbf{A}\,\bar{\mathbf{p}} = \mathbf{B}\,\mathbf{p},
  \label{eq:local_system}
\end{equation}
where the entries of $\mathbf{A}$ and $\mathbf{B}$ are sums of
$\omega$-coefficients from the two subregions sharing each subinterface, and
$\mathbf{p}=(p_{1},p_{2},p_{3},p_{4})^{T}$ collects the four cell pressures.
Substituting into the one sided flux expressions
$\mathbf{f}=\mathbf{C}\bar{\mathbf{p}}+\mathbf{D}\mathbf{p}$, where
$\mathbf{f}=(f_{A},f_{B},f_{C},f_{D})^{T}$ is the subinterface flux vector and
$\mathbf{C},\mathbf{D}$ likewise collect the $\omega$-coefficients, gives
\begin{equation}
  \mathbf{f}
  = \underbrace{\bigl(\mathbf{C}\,\mathbf{A}^{-1}\mathbf{B}
    + \mathbf{D}\bigr)}_{\mathbf{T}}\,\mathbf{p},
  \label{eq:T_mpfa}
\end{equation}
where $\mathbf{T}$ is the $4\times4$ dense transmissibility matrix.  Note that, similar to the two-point flux, the
transmissibility coefficients of $\mathbf{T}$ for \mpfao{} are computed with the geometric
information of the local dual cells.  \label{rsp:inherit}By passing the advantages of \mpfao{}
to the meshless operator, the method also inherits its limitations, such as
monotonicity issues~\cite{aavatsmark2002}.  Accumulating
these local transmissibilities over all interaction regions assembles the global
cell centered \mpfao{} stencil
\begin{equation}
  \sum_{l\in\mathcal{N}(i)} F_{il}(p)
  = \sum_{j\in\mathcal{S}(i)} T_{ij}^{\,\mpfao{}}\,p_{j},
  \label{eq:mpfa_flux}
\end{equation}
whose assembled coefficient $T_{ij}^{\,\mpfao{}}$ links nodes $i$ and $j$;
as in the two-point case, the total mobility is not part of the target and
multiplies the face fluxes. Inserting the assembled \mpfao{} flux~\eqref{eq:mpfa_flux} into the flux
conservation constraint~\eqref{eq:fc_req} yields the multipoint target vector
\begin{equation}
  g_{j}^{\mpfao{}} =
  \begin{cases}
    +\dfrac{1}{V_{i}}\displaystyle\sum_{l\in\mathcal{N}(i)} t_{il,j}
      & j\in\mathcal{S}(i)\setminus\{i\},\\[10pt]
    -\dfrac{1}{V_{i}}\displaystyle\sum_{l\in\mathcal{N}(i)}\sum_{m\neq i} t_{il,m}
      & j = i,\\[8pt]
    0 & \text{otherwise,}
  \end{cases}
  \label{eq:Cflux_mpfa}
\end{equation}
where $t_{il,m}$ is the coefficient of $p_{m}$ in the flux into node
$i$ across $\Gamma_{il}$, the sum of the entries of $\mathbf{T}$ in
Eq.~\eqref{eq:T_mpfa} over the subinterfaces that form $\Gamma_{il}$.
As in the \tpfa{} case, the same KKT system described by~\eqref{eq:kkt} is used here; only the
direction $\mathbf{c}$ and the target $\mathbf{g}_{j}$ change.  For the
\mpfao{} variant, the direction $\mathbf{c}^{\mpfao{}}=[0,0,K_{xx},K_{yy},K_{xy}+K_{yx}]^{T}$, with $\boldsymbol{K}$ the permeability tensor of node $i$, and the multipoint target
$\mathbf{g}_{j}^{\mpfao{}}$ of Eq.~\eqref{eq:Cflux_mpfa} include the
non-K-orthogonal contribution, captured through the inward normals and the
auxiliary midpoint pressures of Eq.~\eqref{eq:subregion_gradient}, resulting in the constrained
meshless operator $m_{ij}^{\mathrm{FC},\mpfao{}}$, whereas for the \fcgfdm{}--\tpfa{}
variant, $\mathbf{c}^{\tpfa{}}$ is chosen for
the Laplacian with target $g_{j}^{\tpfa{}}=C_{\mathrm{flux}}(j)$ of
Eq.~\eqref{eq:Cflux}. From the flux-constrained matrix $[M_{i}^{\,\mathrm{FC}}]$, the discrete
divergence at node $i$ is
\begin{equation}
  \partial_{i}^{D}\,p
  = \sum_{j\in I_{i}}
    \lambda_{t,ij}\bigl(\mathbf{c}^{T}\mathbf{m}_{j}^{i,\mathrm{FC}}\bigr)(p_{j}-p_{i})
  = \sum_{j\in I_{i}} \lambda_{t,ij}\,m_{ij}^{\mathrm{FC}}\,(p_{j}-p_{i}),
  \label{eq:Ldiv}
\end{equation}
where $\mathbf{m}_{j}^{i,\mathrm{FC}}$ is the $j$-th column of
$[M_{i}^{\,\mathrm{FC}}]$ and
$m_{ij}^{\mathrm{FC}}$, Eq.~\eqref{eq:div_coef},
is the flux-constrained meshless operator: for a 2D case, with
$\mathbf{c}=\mathbf{c}^{\tpfa{}}$ it reduces to
the Laplacian $m_{3j}^{i,\mathrm{FC}}+m_{4j}^{i,\mathrm{FC}}$. 
\label{rsp:builtonce}Here $\lambda_{t,ij}$ is the total mobility of the upstream
node of $\Gamma_{ij}$, which multiplies the two-point or multipoint flux of
each face.  Since the entries of the target, the harmonic averages of
geometric and physical factors in Eq.~\eqref{eq:Cflux} or the \mpfao{}
transmissibility coefficients in Eq.~\eqref{eq:Cflux_mpfa}, do not change in
time, and the upstream mobility is not part of the target, the operator
does not need to be rebuilt: it is built once, before time stepping
(Algorithm~\ref{alg:fcgfdm_pressure}), and $\lambda_{t,ij}$ is updated within
the SFI loop (Algorithm~\ref{alg:fcgfdm_transport}).  \label{rsp:prep}This preprocessing statement assumes fixed point locations, absolute permeability and flux geometry; mobility, pressure, fluxes and saturation are still updated. This is of
particular interest for fixed point clouds, compared with the local field-dependent construction in~\cite{suchde2018}.

To solve the system in a sequential fully implicit mode, as highlighted in  
Fig.~\ref{fig:sfi_scheme}, we now cast the flow and transport equations in their residual forms. For flow,
\begin{equation}
  \mathcal{R}_{i}^{p}(p^{n+1},S_{w}^{n+1})
  = V_{i}\,\partial_{i}^{D}p^{n+1} + q_{t,i}\,V_{i} = 0,
  \label{eq:fc_pressure_node}
\end{equation}
where $\mathcal{R}_{i}^{p}$ is the pressure residual at node $i$, $V_{i}$ the
dual cell volume, $\partial_{i}^{D}p^{n+1}$ is the flux-constrained discrete
divergence, $q_{t,i}$ the total source or sink
per unit volume, and the superscript $n+1$ refers to the new time level.  The
conservative  fluxes follow from the same stencil,
\begin{equation}
  F_{ij}^{n+1} = \lambda_{t,ij}\,V_{i}\,m_{ij}^{\mathrm{FC}}\,(p_{j}^{n+1}-p_{i}^{n+1}),
  \label{eq:fc_flux}
\end{equation}
where $F_{ij}^{n+1}$ is the conservative internode flux at the new time level,
$\lambda_{t,ij}$ the total mobility of the upstream node,
$m_{ij}^{\mathrm{FC}}$ the flux-constrained meshless operator, and $p_{i}^{n+1},p_{j}^{n+1}$ the nodal
pressures at the new time level.  And for
transport,
\begin{equation}
  \mathcal{R}_{i}^{w}(p^{n+1},S_{w}^{n+1})
  = \phi_{i}\,V_{i}\,\frac{S_{w,i}^{n+1}-S_{w,i}^{n}}{\Delta t}
  - \sum_{j} f_{w,ij}^{\,\mathrm{up}}\,F_{ij}^{n+1} - q_{w,i} = 0,
  \label{eq:fc_transport}
\end{equation}
where $\mathcal{R}_{i}^{w}$ is the transport residual at node $i$, $\phi_{i}$
is the porosity, $S_{w,i}^{n+1}$ and $S_{w,i}^{n}$ are the water saturations at the new
and old time levels, $\Delta t$ is the time step, $f_{w,ij}^{\,\mathrm{up}}$ is the
upstream fractional flow, and $q_{w,i}$ is the water source or sink. The following algorithms succinctly describe the solution scheme.

\begin{algorithm}[t]
\caption{FC-GFDM operator, built during preprocessing}
\label{alg:fcgfdm_pressure}
\begin{algorithmic}[1]
\Require point cloud $\{\mathbf{x}_{i}\}_{i=1}^{N}$, permeability $\boldsymbol{K}$,
  support parameter $\beta$
\Ensure flux-constrained operator $\{m_{ij}^{\mathrm{FC}}\}$
\State shared face $\Gamma_{il}$, $A_{il}$, $d_{i}$, $d_{l}$ for each mutual pair $(i,l)$
  \Comment{Eq.~\eqref{eq:tpfa_flux}}
\For{$i = 1$ \textbf{to} $N$}
  \State support $I_{i}$ and weighted matrix $[A_{i}]=[X_{i}]^{T}[W_{i}][X_{i}]$
  \State dual cell $\Omega_{i}$ by PEBI/centroid node selection: $V_{i}$, $\mathcal{N}(i)$, $A_{il}$, $\hat{\mathbf{n}}_{il}$
    \Comment{Section~\ref{sec:dualcell}}
  \If{$\Omega_{i}$ face-orthogonal \textbf{and} $\boldsymbol{K}$ isotropic}
    \State $\mathbf{c}\gets\mathbf{c}^{\tpfa{}}$,\quad $\mathbf{g}_{j}\gets\{C_{\mathrm{flux}}(j)\}$
  \Else
    \State $\mathbf{c}\gets\mathbf{c}^{\mpfao{}}$,\quad $\mathbf{g}_{j}\gets\mathbf{g}_{j}^{\mpfao{}}$,\quad
      augment $I_{i}$ if $\mathcal{S}(i)\not\subseteq I_{i}$
  \EndIf
  \State $[M_{i}^{\,\mathrm{FC}}]\gets\mathrm{KKT}(\mathbf{c},\mathbf{g}_{j})$,\quad
    $m_{ij}^{\mathrm{FC}}\gets\mathbf{c}^{T}\mathbf{m}_{j}^{i,\mathrm{FC}}$
    \Comment{Eq.~\eqref{eq:kkt}}
\EndFor
\end{algorithmic}
\end{algorithm}

\begin{algorithm}[t]
\caption{FC-GFDM sequential fully implicit (SFI) time stepping}
\label{alg:fcgfdm_transport}
\begin{algorithmic}[1]
\Require initial state $(\{p^{0}\},\{S_{w}^{0}\})$, sources $\{q_{w,i}\}$,
  steps $N_{t}$, step $\Delta t$, tolerances $\varepsilon_{F},\varepsilon_{t}$,
  operator $\{m_{ij}^{\mathrm{FC}}\}$ from Algorithm~\ref{alg:fcgfdm_pressure}
\Ensure $(\{p^{n+1}\},\{S_{w}^{n+1}\})$, $n=0,\dots,N_{t}-1$
\For{$n = 0$ \textbf{to} $N_{t}-1$}
  \State $\{p^{n+1}\}\gets\{p^{n}\}$,\quad $\{S_{w}^{n+1}\}\gets\{S_{w}^{n}\}$
  \Repeat \Comment{SFI outer loop, Fig.~\ref{fig:sfi_scheme}}
    \State $\lambda_{t,ij}\gets\lambda_{t}(S_{w}^{n+1})$ at the upstream node of $\Gamma_{ij}$
    \State solve $\{\mathcal{R}^{p}(p^{n+1},S_{w}^{n+1})\}=0$ for $\{p^{n+1}\}$
      \Comment{Eq.~\eqref{eq:fc_pressure_node}}
    \State $F_{ij}^{n+1}\gets \lambda_{t,ij}\,V_{i}\,m_{ij}^{\mathrm{FC}}(p_{j}^{n+1}-p_{i}^{n+1})$
      \Comment{Eq.~\eqref{eq:fc_flux}}
    \If{$F_{ij}^{n+1}\ge 0$}
      \State $f_{w,ij}^{\mathrm{up}}\gets f_{w}(S_{w,j}^{n+1})$
    \Else
      \State $f_{w,ij}^{\mathrm{up}}\gets f_{w}(S_{w,i}^{n+1})$
    \EndIf
    \State solve $\{\mathcal{R}^{w}(p^{n+1},S_{w}^{n+1})\}=0$ for $\{S_{w}^{n+1}\}$, all nodes (Newton)
      \Comment{Eq.~\eqref{eq:fc_transport}}
  \Until{$\|\mathcal{R}^{p}\|<\varepsilon_{F}$ \textbf{and} $\|\mathcal{R}^{w}\|<\varepsilon_{t}$}
\EndFor
\end{algorithmic}
\end{algorithm}

\FloatBarrier
\subsection{EDFM Coupling within FC-GFDM}
\label{sec:edfm_fcgfdm}

The \edfm{} formulation of Section~\ref{sec:edfm} represents each fracture as a
lower dimensional manifold embedded in the matrix continuum, and each fracture
intersection as a manifold of an additional lower dimension.  The matrix and fracture
media are governed by their own conservation
equations~\eqref{eq:edfm_matrix} and~\eqref{eq:edfm_fracture}, and are coupled through
the matrix-fracture exchange term and discretized through overlapping point clouds.
Within each medium, the flux-constrained operator of Section~\ref{sec:fc_pressure}
discretizes the flow, and the matrix and fractures couple through nonneighboring
connections.

Within each medium, the transmissibility between neighboring nodes is built through
the flux-constrained meshless operators of Section~\ref{sec:fc_pressure}.  In a
three-dimensional matrix cloud, the transmissibility is
\begin{equation}
  T_{ij} = V_{i}\,\bigl(
    m_{xx,j}^{i,\mathrm{FC}}+m_{yy,j}^{i,\mathrm{FC}}+m_{zz,j}^{i,\mathrm{FC}}\bigr)
  = V_{i}\,C_{\mathrm{flux}}(j),
  \label{eq:T_mm}
\end{equation}
where $i$ is the matrix central node and $j$ a neighbor inside the radius of influence,
$m_{xx,j}^{i,\mathrm{FC}}$, $m_{yy,j}^{i,\mathrm{FC}}$ and
$m_{zz,j}^{i,\mathrm{FC}}$ are the flux-constrained second derivative operators
$\partial_{xx}$, $\partial_{yy}$ and $\partial_{zz}$ of node $i$, the first two
being $m_{3j}^{i,\mathrm{FC}}$ and $m_{4j}^{i,\mathrm{FC}}$ of
Section~\ref{sec:std_gfdm}, and $V_{i}$ is the matrix control volume. The permeability enters through $C_{\mathrm{flux}}(j)$ of Eq.~\eqref{eq:Cflux}. \label{rsp:eqfiftythree}In the fracture
cloud, the transmissibility is defined through the same operators, Eq.~\eqref{eq:T_mm} with the fracture node volume. For an inclined fracture, Eq.~\eqref{eq:T_mm} is rotated to in-plane coordinates and the normal; the Laplacian is invariant, and without extent along the normal only the in-plane derivatives remain.

The matrix-fracture connection between matrix node $i$ and fracture node $f$ is
the harmonic average of the matrix and fracture half
transmissibilities~\cite{rao2022}:
\begin{equation}
  T_{if} = \left(
    \frac{\langle d\rangle_{if}}{k_{m}\,A_{if}}
    + \frac{w_{f}}{2\,k_{f}\,A_{if}}
  \right)^{-1},
  \label{eq:T_mf}
\end{equation}
where $A_{if}$ is the area of the fracture plane crossing the matrix control
volume $\Omega_{i}$, $\langle d\rangle_{if}$ is the volume averaged normal distance
from $\Omega_{i}$ to that plane point, $w_{f}$ is the aperture, $k_{m}$ is the matrix
permeability, and $k_{f}$ is the fracture permeability.  For two distinct fracture planes that
intersect, the connection is through the shared segment with the same harmonic average:
\begin{equation}
  T_{f_{1}f_{2}} = \left(
    \frac{\langle d\rangle_{f_{1}}}{k_{f_{1}}\,w_{f_{1}}\,L_{f_{1}f_{2}}}
    + \frac{\langle d\rangle_{f_{2}}}{k_{f_{2}}\,w_{f_{2}}\,L_{f_{1}f_{2}}}
  \right)^{-1}
  = \frac{L_{f_{1}f_{2}}}
         {\dfrac{\langle d\rangle_{f_{1}}}{k_{f_{1}}\,w_{f_{1}}}
          +\dfrac{\langle d\rangle_{f_{2}}}{k_{f_{2}}\,w_{f_{2}}}},
  \label{eq:T_fc}
\end{equation}
where $L_{f_{1}f_{2}}$ is the length of the intersection segment shared by
$F_{1}$ and $F_{2}$, $w_{f_{1}}$ and $w_{f_{2}}$ are the apertures and
$k_{f_{1}}$ and $k_{f_{2}}$ the permeabilities of fracture planes $F_{1}$ and
$F_{2}$, respectively, and $\langle d\rangle_{f_{1}}$ and $\langle d\rangle_{f_{2}}$ are the
average normal distances from nodes $f_{1}$ and $f_{2}$ , respectively, to the intersection
line.

\begin{figure}[!htbp]
\centering
\includegraphics[width=\textwidth]{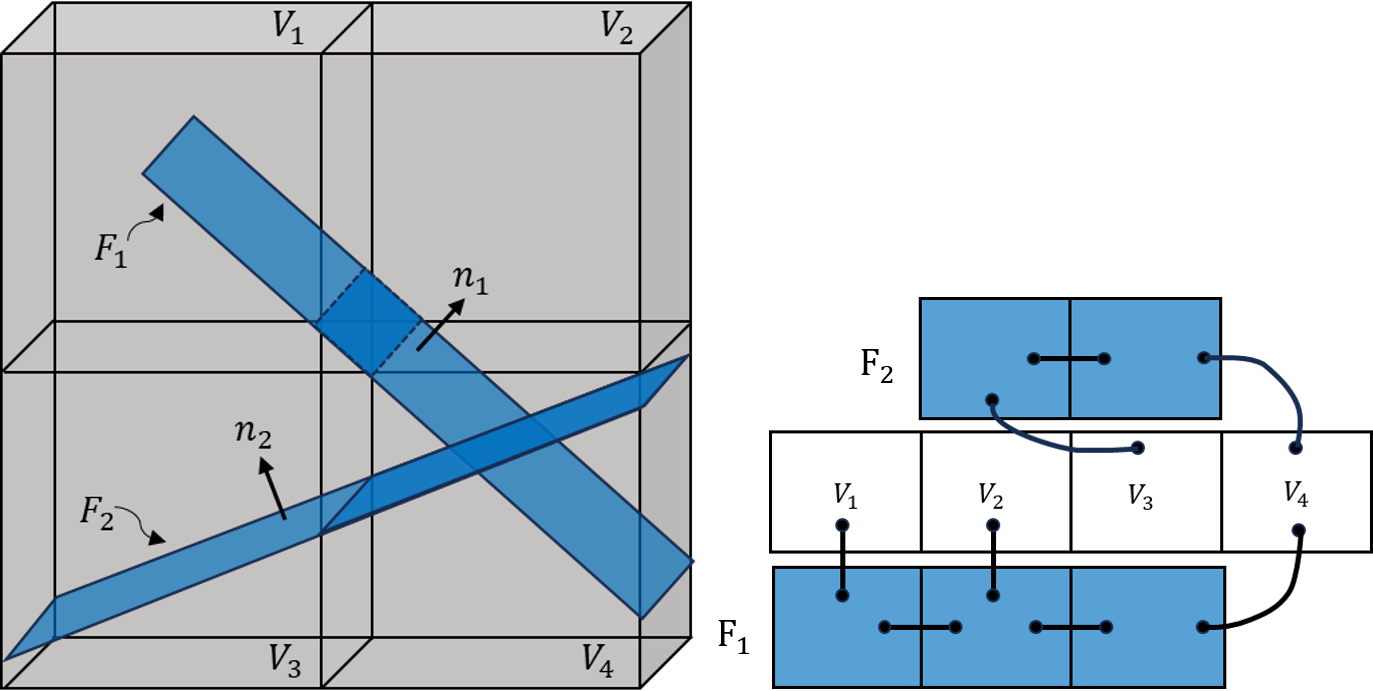}
\caption{Nonneighboring connection types in the \edfm{} formulation.
Left: fractures $F_{1}$ and $F_{2}$ crossing the matrix cells
$V_{1}$--$V_{4}$ with interface normals $\mathbf{n}_{1},\mathbf{n}_{2}$.
Right: the resulting matrix-fracture and fracture intersection connections.
Adapted from Poli et al.~\cite{poli2024}.}
\label{fig:edfm_connections}
\end{figure}

The nonneighboring fluxes are appended without altering the flux-constrained
stencil: each node adds the flux across its nonneighboring
connections to the conservative balance~\eqref{eq:fc_pressure_node}, with the
transmissibility taken from~\eqref{eq:T_mf} or~\eqref{eq:T_fc}.  Assembling both matrix and fracture clouds results in the coupled system
\begin{equation}
  \begin{pmatrix} [A_{mm}] & [A_{mf}] \\ [A_{mf}]^{T} & [A_{ff}] \end{pmatrix}
  \begin{pmatrix} \{p_{m}\} \\ \{p_{f}\} \end{pmatrix}
  =
  \begin{pmatrix} \{Q_{m}\} \\ \{Q_{f}\} \end{pmatrix},
  \label{eq:block_system}
\end{equation}
where the diagonal block $[A_{mm}]$ assembles the matrix
transmissibilities~\eqref{eq:T_mm}, $[A_{ff}]$ the fracture
transmissibilities augmented by the intersection
transmissibilities~\eqref{eq:T_fc}, the off diagonal block $[A_{mf}]$ the
matrix-fracture transmissibilities~\eqref{eq:T_mf}, and $\{p_{m}\}$, $\{p_{f}\}$
and $\{Q_{m}\}$, $\{Q_{f}\}$ collect the matrix and fracture pressures and
sources, respectively.

\FloatBarrier
\section{Numerical Experiments and Discussion}
\label{sec:experiments}

In this section, our \fcgfdm{} is assessed through a sequence of numerical setups of
different physical and geometric conditions. Throughout, the Matlab Reservoir
Simulation Toolbox (MRST)~\cite{lie2019} is used to provide counterpart mesh-based FV reference solutions to compare against. Test Case~1 verifies that the Flux-Constrained meshless operator
reproduces the single phase problem of the target finite volume method scheme, namely the TPFA method.  Test Case~2 presents the \mpfao{} method with full tensor permeability, and Test Case 3 presents nonorthogonal and irregular clouds with the \fcgfdm{}--\mpfao{}.  Test
Case~4 deals with two-phase transport problems in 2D and 3D.  Finally, Test Case~5 presents
the fracture setups. \label{rsp:expected}Since the target enters the constraint, agreement with the reference is expected; the tests therefore also quantify local mass conservation and the accuracy under refinement. \label{rsp:beta}The support radius parameter is set to $\beta=2$ ($r_{m}=2h$) throughout this work. \label{rsp:supports}Each support contains the nodes within $r_{m}$; where fewer than nine, as at a corner, $r_{i}$ is 1.01 times the distance to the ninth nearest node. Along a straight boundary, the zero weights at $r_{m}$ leave $[A_{i}]$ singular; the constraint fixes the missing direction, which involves the second derivative normal to the boundary, so Eq.~\eqref{eq:kkt} still has a unique solution.

\subsection{Test Case 1: single phase flow problem}
\label{sec:tc1}
In this example, we solve the incompressible pressure equation~\eqref{eq:pressure} on a homogeneous, isotropic domain with properties given in Table~\ref{tab:common_params}. 
\begin{table}[!htbp]
\centering
\caption{Geometric, petrophysical, and discretization parameters for Test
Case~1.}
\label{tab:common_params}
\begin{tabular}{@{}lll@{}}
\toprule
Parameter & Value & Unit \\
\midrule
Domain size $L_x \times L_y$         & $100 \times 100$            & m \\
Reservoir thickness $h_z$            & $10$                        & m \\
Characteristic spacing $h$           & $5$                         & m \\
Matrix permeability $k$              & $100$ ($9.87\times10^{-14}$) & mD (m$^2$) \\
Matrix porosity $\phi$               & $0.1$                       & -- \\
Fluid viscosity $\mu$                & $2.0$                       & cP \\
Support radius parameter $\beta$     & $2.0$                       & -- \\
Support radius $r_m = \beta h$       & $10$                        & m \\
Dual cell mode                       & PEBI              & -- \\
Finite volume reference              & MRST (\tpfa{})    & -- \\
\bottomrule
\end{tabular}
\end{table}

Flow is driven horizontally by Dirichlet conditions on the lateral boundaries,
$p = 14$~MPa on the left and $p = 7$~MPa on the
right, and no-flow conditions on the top and bottom boundaries.  The meshless solution
uses a regular cloud of $21 \times 21 = 441$ nodes with the PEBI dual cell and the \tpfa{} constraint
with  $\mathbf{c}^{\tpfa{}} = [0,0,1,1,0]^{T}$.  The MRST reference solution was obtained using
the \texttt{incompTPFA} solver on the  $20 \times 20$ Cartesian grid.
Because the cloud is regular, the PEBI interfaces are face orthogonal and the
two-point flux is $O(h^{2})$-consistent.

\begin{figure}[!htbp]
\centering
\includegraphics[width=\textwidth]{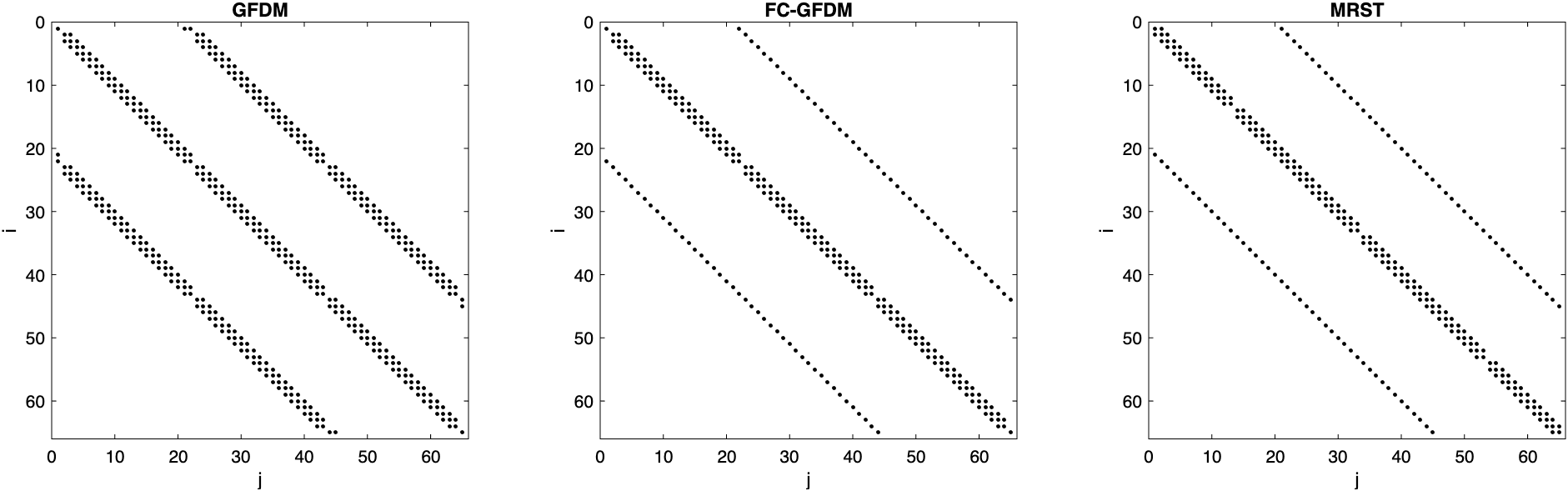}
\caption{Sparsity Matrices, 
Left: standard GFDM; middle:
\fcgfdm{}--\tpfa{}; right: MRST \tpfa{}
.}
\label{fig:tc1_sparsity}
\end{figure}

Figure~\ref{fig:tc1_sparsity} compares the incidence matrices of GFDM, FC-GFDM, and MRST.  Note that the matrices are cropped to a size of $65\times65$ to enhance structure visibility. The conventional GFDM with the same support radius constructs a stencil with a nine-point footprint ($\mathrm{nnz} = 3721$).  Our \fcgfdm{}
folds this onto the geometric neighbors
$\mathcal{N}(i) \cup \{i\}$,  and yields the usual five point stencil of a finite volume operator ($\mathrm{nnz} = 2121$); the MRST \tpfa{} reference results in $\mathrm{nnz} = 1920$.  The small difference in nnz between \fcgfdm{} and TPFA is a result of the boundary nodes. The node cloud in \fcgfdm{} wraps the domain from boundary to boundary with $441$ nodes while TPFA-FV is a cell-centered formulation with $400$ cells in this example. 

\begin{figure}[!htbp]
\centering
\includegraphics[width=\textwidth]{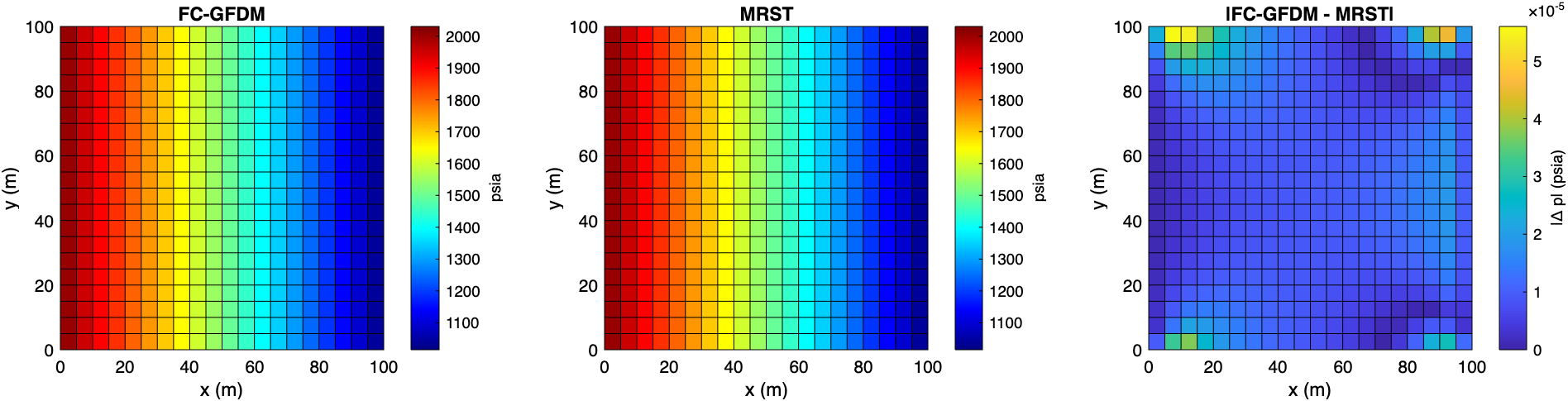}
\caption{Single phase pressure on the $100\times100$~m domain.
Left: \fcgfdm{}--\tpfa{}; middle: MRST \tpfa{}; right: pointwise difference
($\max|\Delta p| = 5.599\times10^{-5}$~psia, $\approx 3\times10^{-8}$
relative), confined to the boundary cells.}
\label{fig:tc1_pressure}
\end{figure}

Figure~\ref{fig:tc1_pressure} compares the absolute difference in the pressure
results.  As can be seen, the
\fcgfdm{} pressure solution agrees remarkably well with the MRST results with a maximum absolute difference of $\max|\Delta p| = 5.599 \times 10^{-5}$~psia ($\approx 3\times10^{-8}$ relative) at the boundaries.

\begin{figure}[!htbp]
\centering
\includegraphics[width=0.5\textwidth]{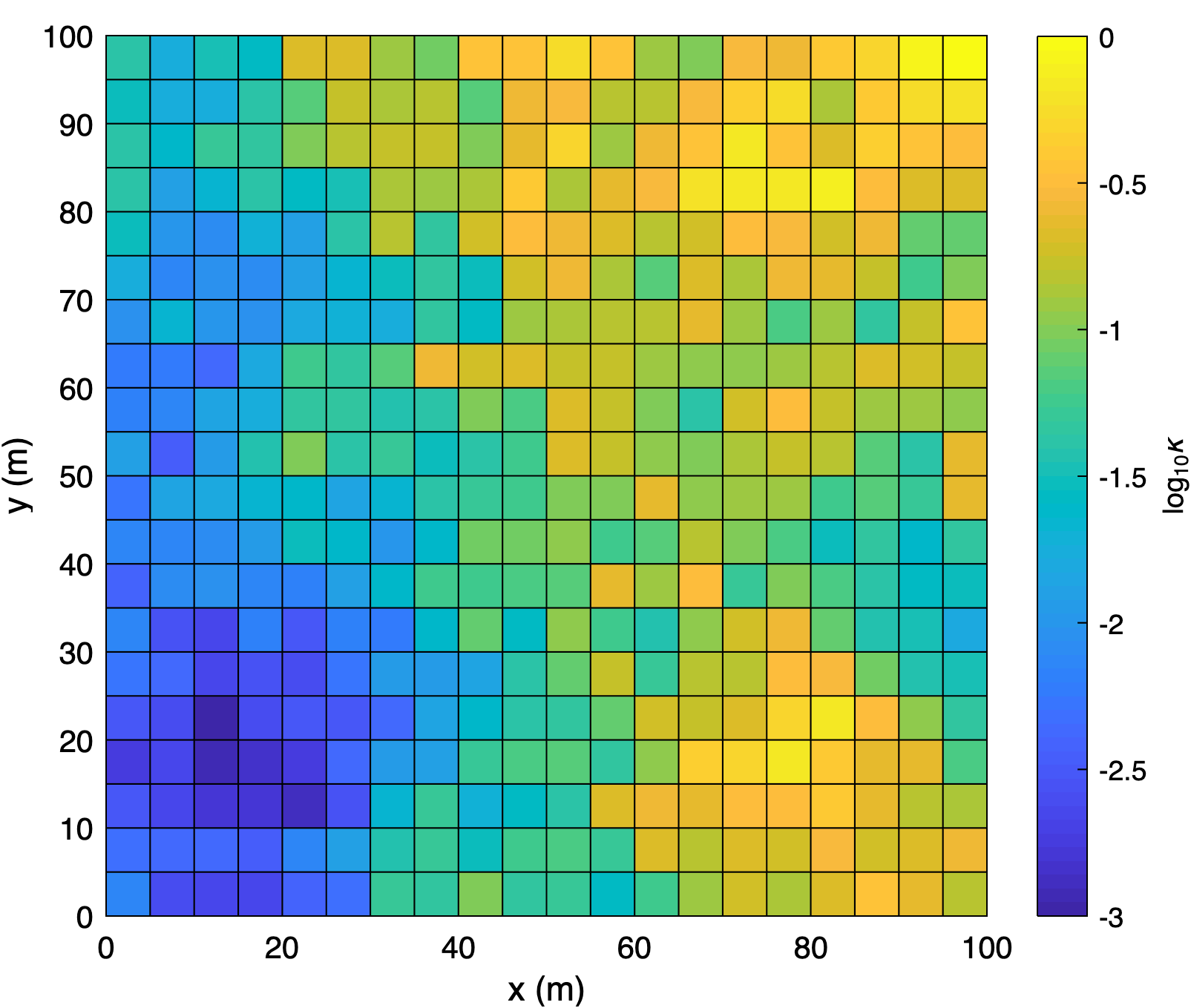}
\caption{Permeability multiplier $\kappa$: horizontal permeability of cells 1--20
in $x$ and $y$ of layer~15 of the SPE10 model, rescaled in log space to
$[10^{-3},1]$.}
\label{fig:perm}
\end{figure}

\begin{figure}[!htbp]
\centering
\includegraphics[width=\textwidth]{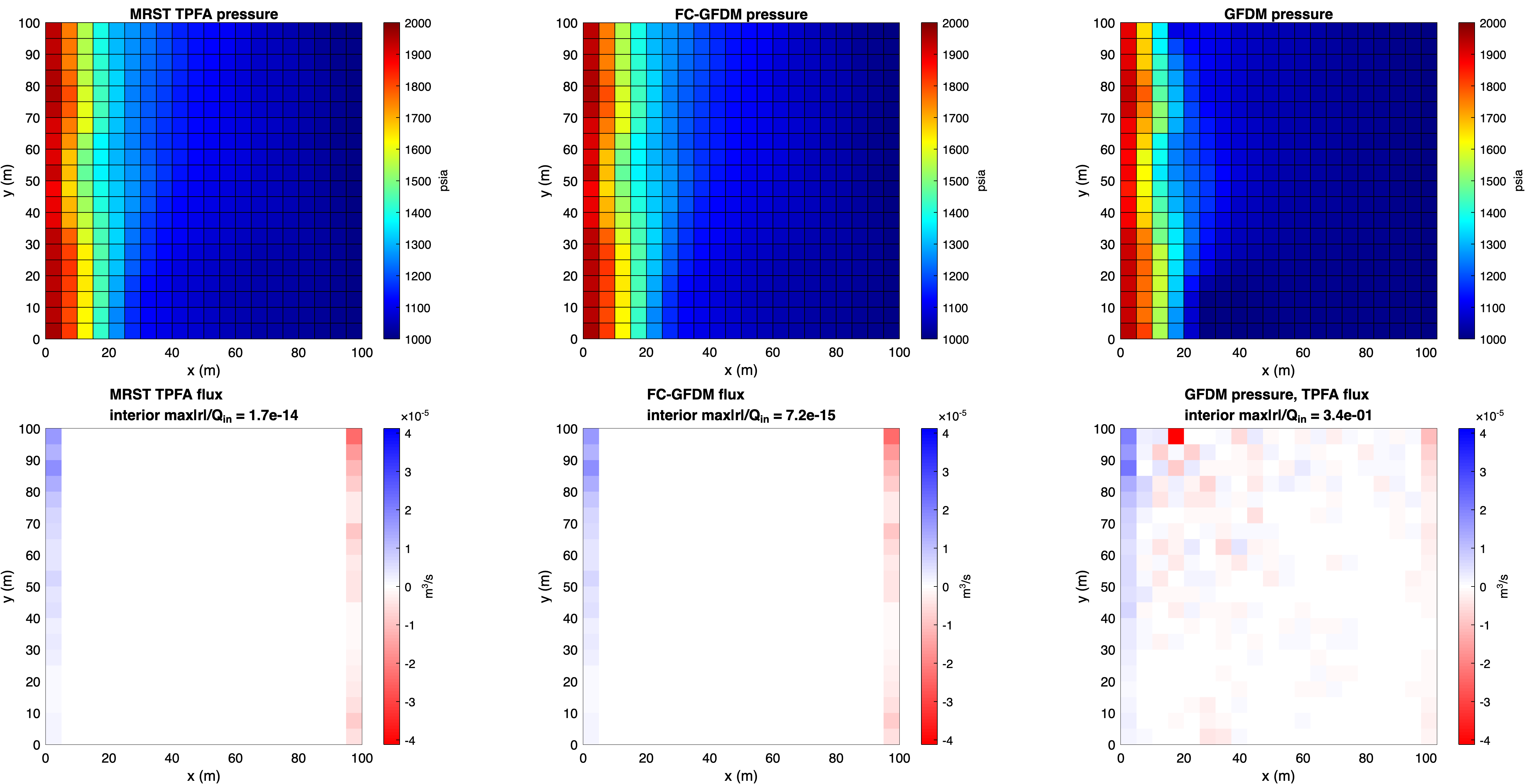}
\caption{Heterogeneous case, contrast 1000:1.  Pressure (top) and local
mass balance, outflow minus inflow of each cell (bottom), for MRST TPFA (left),
\fcgfdm{} (center) and GFDM (right).}
\label{fig:conservation}
\end{figure}

\FloatBarrier
\label{rsp:cons}To showcase the local mass conservation property, we solve the problem of
Table~\ref{tab:common_params} on $20\times20$ cells, with the nodes at the cell
centers, $p=2000$~psia on the left, $p=1000$~psia on the right and no flow
elsewhere.  Moreover, we condition the problem to a permeability contrast of 1000:1;
the permeability of Table~\ref{tab:common_params} is multiplied by the
horizontal permeability of cells 1--20 in $x$ and $y$ of layer~15 of the SPE10
model~\cite{christie2001}, rescaled in log space to $[10^{-3},1]$
(Fig.~\ref{fig:perm}).  Fig.~\ref{fig:conservation} shows a quantitative difference
in the divergence of MRST TPFA, \fcgfdm{} and GFDM through the local mass
balance, i.e., the outflow minus the inflow of each cell; additionally, it serves to
assess visually the local mass conservation; it is noted that \fcgfdm{} and MRST TPFA conserve
mass locally, whereas GFDM shows an imbalance spread over the interior cells.  Table~\ref{tab:conservation} gives the maximum and the root mean square (RMS) of the local mass balance over
the interior cells, relative to the inflow $Q_{\mathrm{in}}$: \fcgfdm{} and MRST
TPFA remain within machine precision, whereas GFDM reaches upto 34\% of $Q_{\mathrm{in}}$ and 2.2\% in RMS. Here $Q_{\mathrm{in}}>0$ is the total inflow through the left boundary, computed from the \fcgfdm{} solution and used for all methods; $e_{i}=|\sum_{l\in\mathcal{N}(i)}F_{il}|/Q_{\mathrm{in}}$, with $F_{il}$ the flux into cell $i$ through face $il$, and the $N_{\mathrm{int}}=360$ interior cells are those not adjacent to the left and right boundaries. MRST TPFA and \fcgfdm{} are compared through their own face fluxes, Eq.~\eqref{eq:fc_flux} for \fcgfdm{}, each shared by the two cells of the face, and GFDM through the TPFA fluxes of its pressure. In the lower row of Fig.~\ref{fig:conservation}, the scale, in m$^{3}$/s, runs from red (net inflow) to blue (net outflow), symmetric about zero and common to all methods.

\begin{table}[!htbp]
\centering
\caption{Local mass balance relative to $Q_{\mathrm{in}}$.}
\label{tab:conservation}
\begin{tabular}{lcc}
\toprule
Method & $\max_{i}e_{i}$ & $(N_{\mathrm{int}}^{-1}\sum_{i}e_{i}^{2})^{1/2}$ \\
\midrule
MRST TPFA & $1.7\times10^{-14}$ & $3.1\times10^{-15}$ \\
\fcgfdm{} & $7.2\times10^{-15}$ & $1.7\times10^{-15}$ \\
GFDM & $3.4\times10^{-1}$ & $2.2\times10^{-2}$ \\
\bottomrule
\end{tabular}
\end{table}

\begin{figure}[!htbp]
\centering
\includegraphics[width=\textwidth]{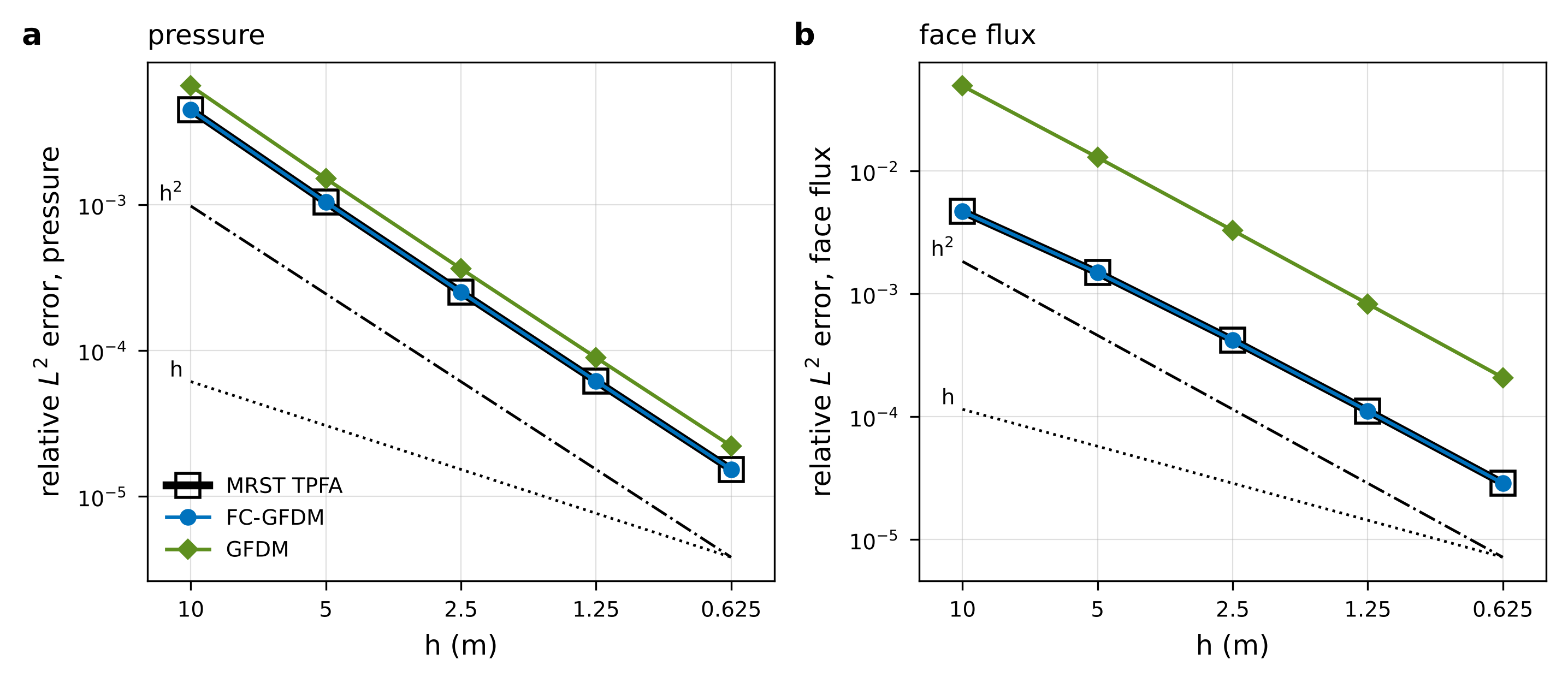}
\caption{Relative $L^{2}$ errors under refinement
of the nodal pressure (left) and the face flux (right) on regular point
clouds; Reference lines are proportional to $h$ and $h^{2}$; their vertical offsets are arbitrary.}
\label{fig:refinement}
\end{figure}

\FloatBarrier
\label{rsp:refine}The accuracy under refinement is assessed on the same domain,
with homogeneous permeability, Dirichlet data on the whole boundary and the
manufactured pressure $p=P_{0}\bigl(\sin(3\pi x/2L)\cos(\pi y/L)+x/L\bigr)$,
with the matching source $q_{t}=-\nabla\cdot(k\lambda_{t}\nabla p)$ in Eq.~\eqref{eq:pressure}, with $L=100$~m and $P_{0}=500$~psia.  Regular point clouds of spacing
$h=10$, $5$, $2.5$, $1.25$ and $0.625$~m are used; at each $h$, the cloud and
its local dual cells, in PEBI mode, are rebuilt.  \fcgfdm{}, with the TPFA
target, and GFDM are solved on the same cloud; MRST TPFA is solved on a grid
whose cell centers are the nodes with the boundary cells at the exact
pressure, and serves as the finite volume reference.
Fig.~\ref{fig:refinement} gives the relative
$L^{2}$ errors of the nodal pressure and of the flux through the interior
faces.  \fcgfdm{} and MRST TPFA give the same errors; their pressures
differing by less than $10^{-13}$ of the maximum pressure, and show approximately second-order convergence in both pressure and flux on the refined regular clouds.  GFDM also converges at second order,
but its flux error is 7 to 11 times larger than that of \fcgfdm{}.  This refinement study concerns smooth solutions with homogeneous permeability on regular clouds.

\FloatBarrier
\subsection{Test Case 2: full tensor permeability}
\label{sec:tc2}

This test case demonstrates our \fcgfdm{} MPFA method for modeling tensorial flow on regular grids. A full permeability tensor
whose principal axes are rotated relative to the point cloud is applied:
\begin{equation}
  \boldsymbol{K} = \mathbf{R}(\theta)\,
    \mathrm{diag}(k_{1},k_{2})\,\mathbf{R}(\theta)^{T},
  \qquad
  \mathbf{R}(\theta) =
  \begin{bmatrix} \cos\theta & -\sin\theta \\
                  \sin\theta &  \cos\theta \end{bmatrix},
  \label{eq:tensorK}
\end{equation}
where $k_{1}$ and $k_{2}$ are the principal permeability values,
$\mathbf{R}(\theta)$ is the rotation matrix, and $\theta$ is the rotation angle.

\begin{figure}[!htbp]
\centering
\includegraphics[width=\textwidth]{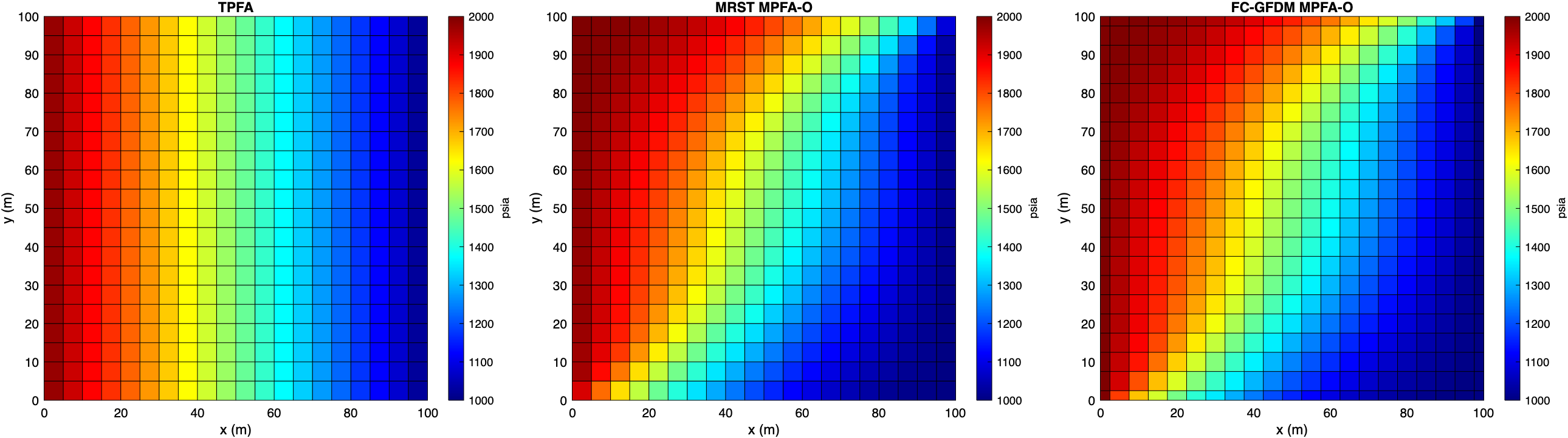}
\caption{Pressure fields for the full tensor case on a regular grid
($k_{1}=100$~mD, $k_{2}=10$~mD, $\theta=30^{\circ}$).  Left: \tpfa{}; center:
MRST \mpfao{}; right: \fcgfdm{} \mpfao{}.}
\label{fig:pressure_comparison}
\end{figure}

Figure~\ref{fig:pressure_comparison} depicts the pressure solution
with $k_{1}=100$~mD, $k_{2}=10$~mD, and $\theta=30^{\circ}$, for 
\tpfa{}, \mpfao{}, and our \fcgfdm{}. As in the previous case, our \fcgfdm{} result is indistinguishable from its MRST \mpfao{} counterpart.

\FloatBarrier
\subsection{Test Case 3: nonorthogonal and irregular clouds}
\label{sec:tc3}

In this example, we showcase nonorthogonality and irregular clouds by perturbing the interior nodes of the regular spacing so that the consistency of the meshless  operator is examined.

\begin{figure}[!htbp]
\centering
\includegraphics[width=\textwidth]{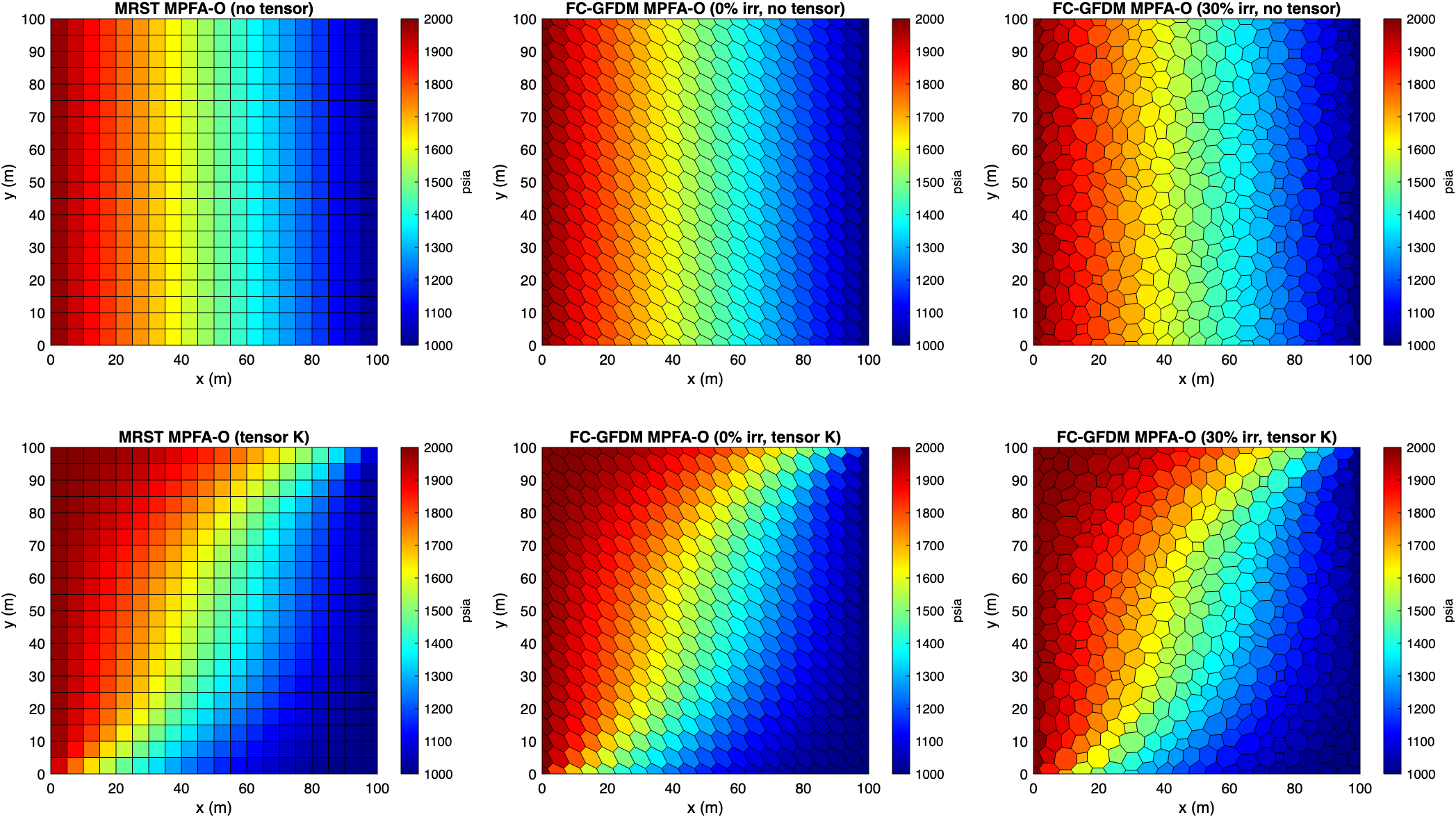}
\caption{\fcgfdm{} and MRST \mpfao{} pressure on the regular and 30\% irregular
clouds ($k_{1}=100$~mD, $k_{2}=10$~mD, $\theta=30^{\circ}$ for the tensor case).
Top row with isotropic permeability; bottom row with full tensor permeability.  Left:
MRST \mpfao{}; center: \fcgfdm{} 0\% irregular; right: \fcgfdm{} 30\%
irregular.}
\label{fig:irregular_comparison}
\end{figure}

Figure~\ref{fig:irregular_comparison} shows the pressure profiles for regular and 30\% irregular clouds, compared against MRST
\mpfao{} reference solutions, for both isotropic and full tensor permeability. As can be seen, our \fcgfdm{} solutions match those of the MRST reference solutions. This example demonstrates our formulation's ability to handle nonorthogonal irregular point clouds via the \mpfao{} flux constraint. Alternative flux constraints (e.g., MPFA variants) for more complex geometries and highly unstructured grids can certainly be embedded in the \fcgfdm{} formulation.

\FloatBarrier
\subsection{Test Case 4: two-phase transport in 2D and 3D}
\label{sec:tc4}

Here, we solve the transport problem in a 2D and 3D setting, comparing the saturation evolution as the front advances.  Fluid, rock, well, and discretization data are given in Table~\ref{tab:tc4_params}.

\begin{table}[!htbp]
\centering
\caption{Geometric, petrophysical, and discretization parameters for Test
Case~4.}
\label{tab:tc4_params}
\begin{tabular}{@{}lll@{}}
\toprule
Parameter & Value & Unit \\
\midrule
\multicolumn{3}{@{}l}{\textit{Reservoir and discretization data}}\\
\midrule
Domain size $L_x\times L_y$              & $100\times100$       & m \\
Reservoir thickness $h_z$                & $10$                 & m \\
Characteristic spacing $h$               & $5$                  & m \\
\fcgfdm{} nodes $n_x\times n_y$          & $21\times21$         & -- \\
Principal permeabilities $k_1,\,k_2$     & $100,\ 10$           & mD \\
Permeability rotation angle $\theta$     & $60$                 & $^{\circ}$ \\
Matrix porosity $\phi$                   & $0.20$               & -- \\
Support radius parameter $\beta$          & $2.0$                & -- \\
Support radius $r_m=\beta h$             & $10$                 & m \\
Dual cell mode                           & centroid             & -- \\
Maximum node irregularity                & $30$                 & \% \\
\midrule
\multicolumn{3}{@{}l}{\textit{Fluid and rock data}}\\
\midrule
Water viscosity $\mu_w$                  & $0.5$                & cP \\
Oil viscosity $\mu_o$                    & $2.0$                & cP \\
Connate water $S_{wc}$                   & $0.0$                & -- \\
Residual oil $S_{or}$                    & $0.0$                & -- \\
Corey exponents $n_w=n_o$                & $2.0$                & -- \\
Endpoint $k_{rw}^{\max}=k_{ro}^{\max}$   & $1.0$                & -- \\
Initial water saturation $S_w^{0}$       & $0.0$                & -- \\
\midrule
\multicolumn{3}{@{}l}{\textit{Well and operating data}}\\
\midrule
Water injection rate $q_{\mathrm{inj}}$  & $2\times10^{-4}$     & m$^3$/s \\
Producer BHP                             & $8$ ($1160$)         & MPa (psia) \\
Wellbore radius $r_w$                    & $0.10$               & m \\
Pore volumes injected (PVI)              & $0.60$               & -- \\
\bottomrule
\end{tabular}
\end{table}

\begin{figure}[!htbp]
\centering
\includegraphics[width=\textwidth]{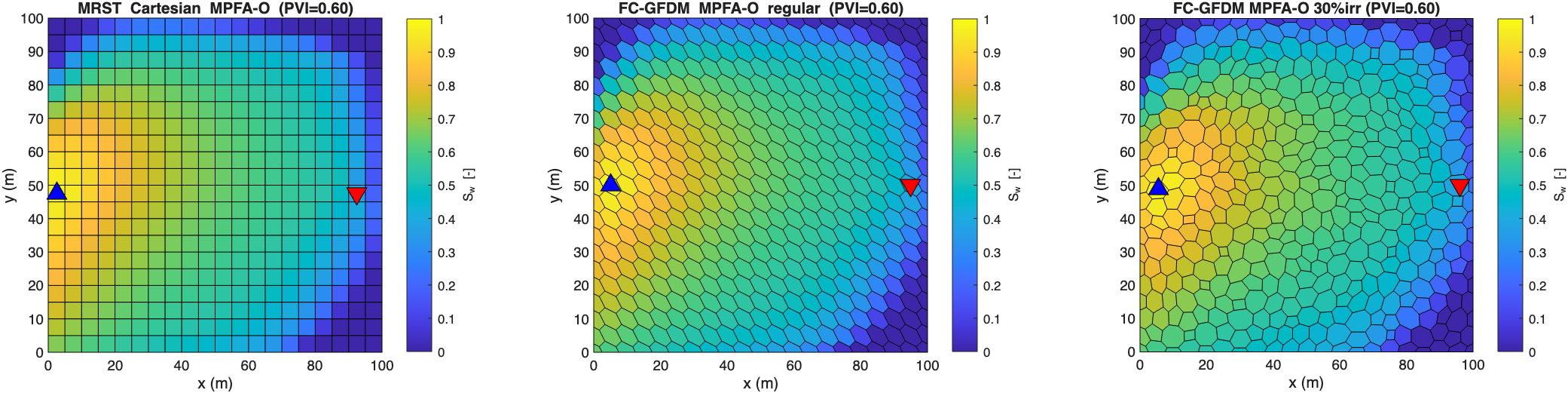}
\caption{Water saturation at $0.60$ pore volume injected. Left: MRST Cartesian; center: \fcgfdm{} regular
cloud; right: \fcgfdm{} 30\% irregular cloud.}
\label{fig:saturation}
\end{figure}

Figure~\ref{fig:saturation} shows the water saturation at $0.60$ pore volume
injected. Water enters at the injector (blue triangle) on the left and displaces oil toward the producer on the right (red triangle), and the swept region forms a front that departs from the horizontal line between the wells, following the principal anisotropy direction.  The three
discretizations agree: the \fcgfdm{} solutions on the regular and the 30\%
irregular cloud reproduce the swept region and the front position of the MRST
reference solution.  

\begin{figure}[!htbp]
\centering
\includegraphics[width=\textwidth]{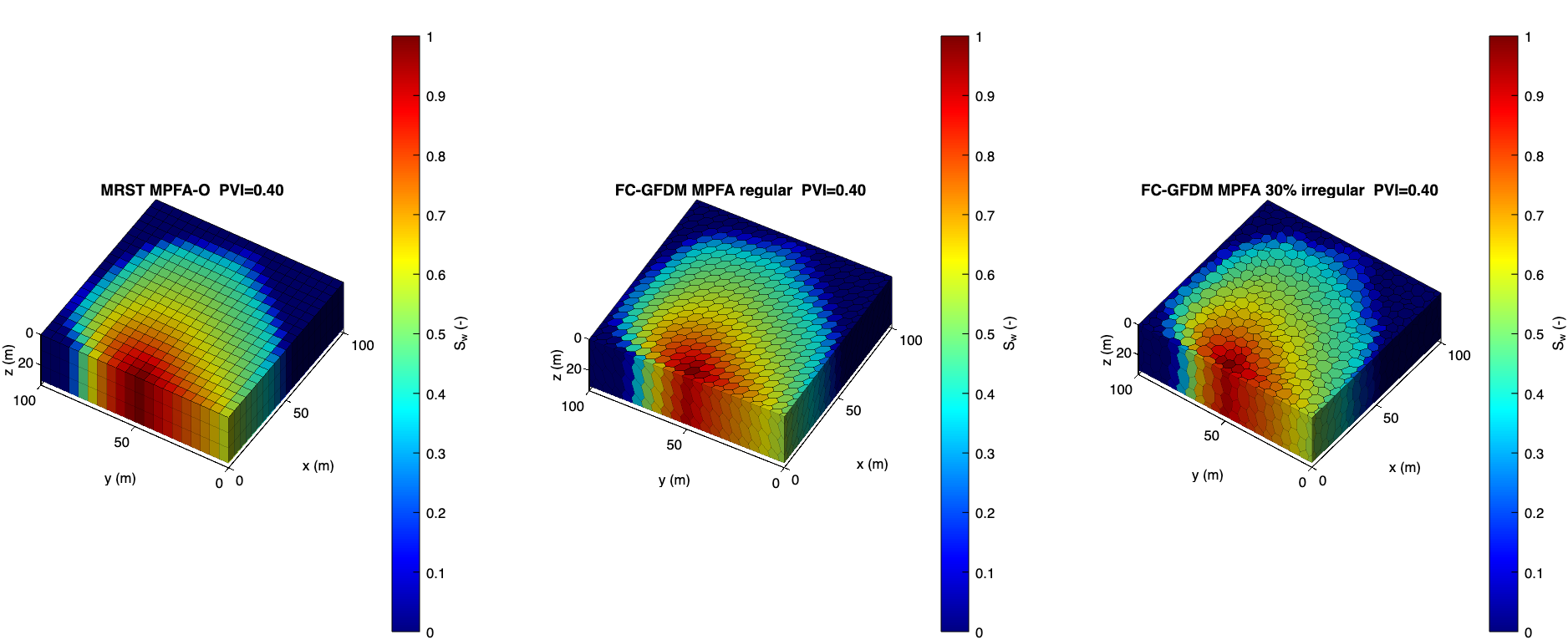}
\caption{Three-dimensional water saturation at $0.40$ pore volume injected on
centroid dual cells.  Left: MRST \mpfao{}; center: \fcgfdm{} regular cloud;
right: \fcgfdm{} 30\% irregular cloud.}
\label{fig:saturation_3d}
\end{figure}

Figure~\ref{fig:saturation_3d} extends the displacement to 3D at
$0.40$ pore volume injected, again on centroid dual cells, comparing the MRST
reference solution with those of \fcgfdm{} on regular and 30\% irregular
3D clouds.  It can be seen that the three solutions agree on the extent and shape of the swept region, showing agreement of the saturation fields for three-dimensional regular and irregular point clouds.

\FloatBarrier
\subsection{Test Case 5: fractured reservoir via EDFM}
\label{sec:tc5}

\begin{figure}[!htbp]
\centering
\includegraphics[width=\textwidth]{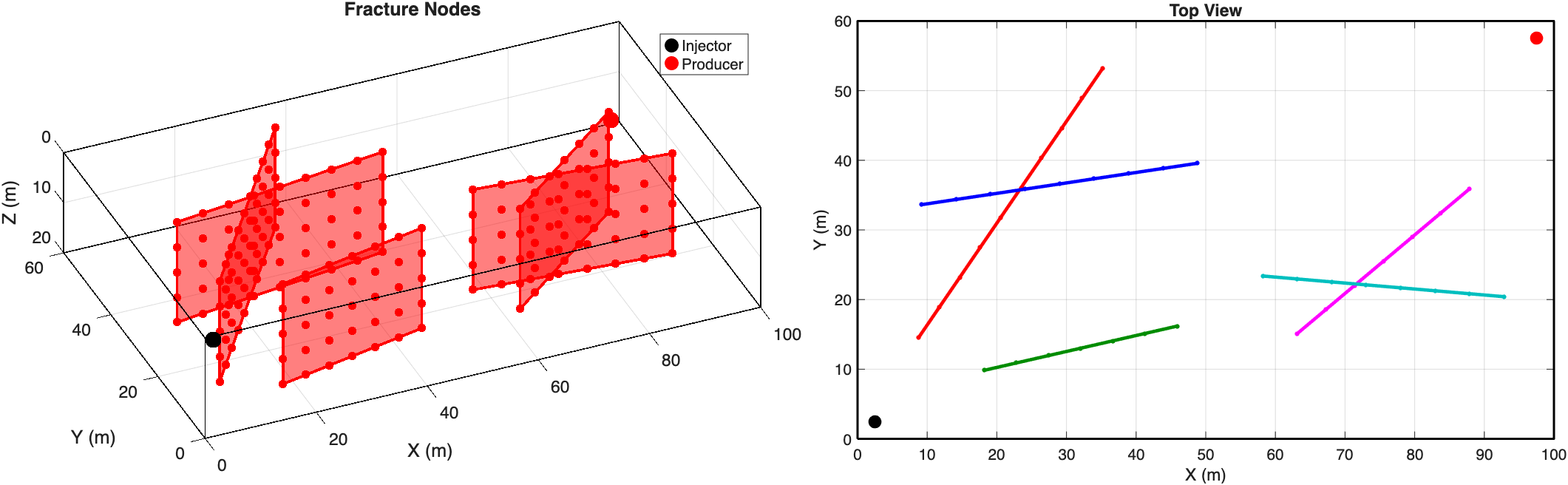}
\caption{Nontilted fracture network.  Left: 3D fracture nodes; right: top view.}
\label{fig:tc5_setup}
\end{figure}

\begin{figure}[!htbp]
\centering
\includegraphics[width=\textwidth]{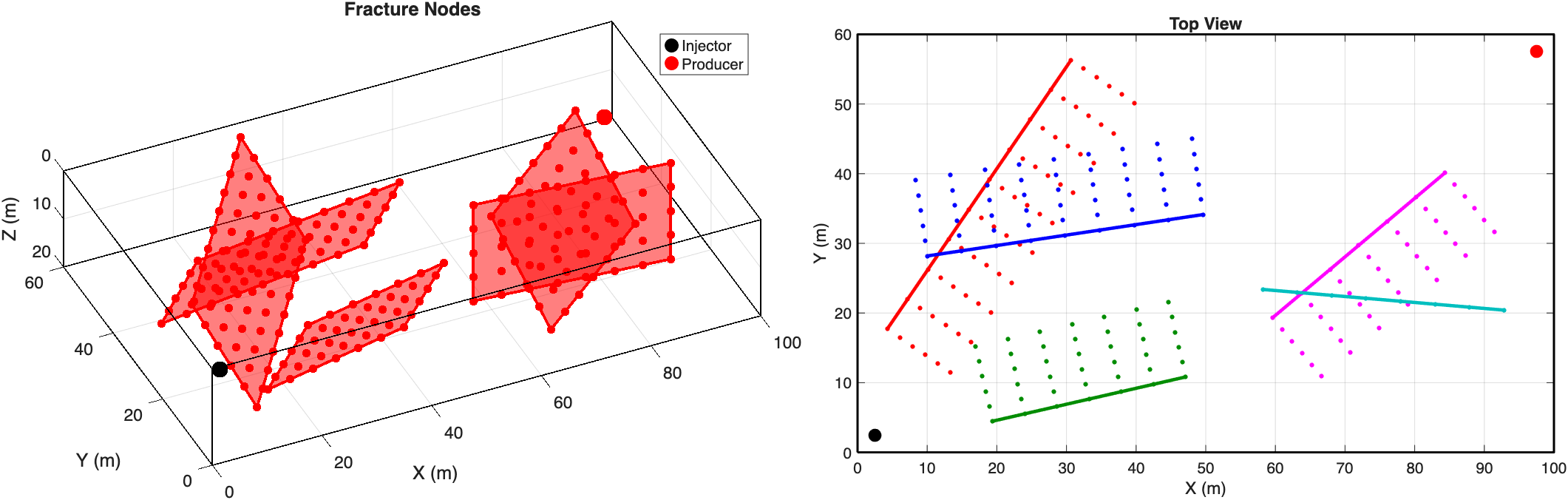}
\caption{Tilted fracture network.  Left: 3D fracture nodes; right: top view.}
\label{fig:tc5_tilted}
\end{figure}

In this final example, we simulate a fractured reservoir using the \edfm{} framework. To showcase the geometric versatility of the meshless discretization, the same network is built in two configurations:
Figure~\ref{fig:tc5_setup} shows the nontilted arrangement with vertical
fractures, and Figure~\ref{fig:tc5_tilted} shows the tilted arrangement with most
of the fractures dipping out of the vertical plane.

The rotation-invariant nature of the meshless operators eliminates directional bias in coupling calculations and significantly simplifies the handling of arbitrarily oriented and intersecting fractures.  We exploit this property in the tilted configuration studied here,
in which fractures of different orientation, length, and position are simulated
through an injector to producer pair.  Table~\ref{tab:tc5_params} lists the
geometry and simulation parameters used in the example.

\begin{table}[!htbp]
\centering
\caption{Simulation parameters for the fractured reservoir test case.}
\label{tab:tc5_params}
\begin{tabular}{@{}lll@{}}
\toprule
Parameter & Value & Unit \\
\midrule
\multicolumn{3}{@{}l}{\textit{Reservoir data}}\\
\midrule
Domain $L_x\times L_y\times L_z$        & $100\times60\times20$        & m \\
Matrix grid $n_x\times n_y\times n_z$   & $20\times12\times4$          & -- \\
Support radius parameter $\beta$         & $2.0$                        & -- \\
Matrix permeability $k_m$                & $1$                          & mD \\
Matrix porosity $\phi_m$                 & $0.10$                       & -- \\
Fracture permeability $k_f$              & $10\,000$                    & mD \\
Fracture aperture $w_f$                  & $0.009$                      & m \\
Fracture porosity $\phi_f$               & $0.30$                       & -- \\
Water viscosity $\mu_w$                  & $0.5$                        & cP \\
Oil viscosity $\mu_o$                    & $2.0$                        & cP \\
Connate water $S_{wc}$                   & $0.20$                       & -- \\
Residual oil $S_{or}$                    & $0.20$                       & -- \\
Corey exponents $n_w=n_o$                & $2.0$                        & -- \\
Endpoint $k_{rw}^{\max}=k_{ro}^{\max}$   & $0.80$                       & -- \\
Initial water saturation $S_w^{0}$       & $0.30$                       & -- \\
\midrule
\multicolumn{3}{@{}l}{\textit{Production and injection well data}}\\
\midrule
Water injection rate                     & $65$                         & bbl/d \\
Producer BHP                             & $1000$                       & psia \\
Total time                               & $250$                        & day \\
\bottomrule
\end{tabular}
\end{table}

\begin{figure}[!htbp]
\centering
\includegraphics[width=\textwidth]{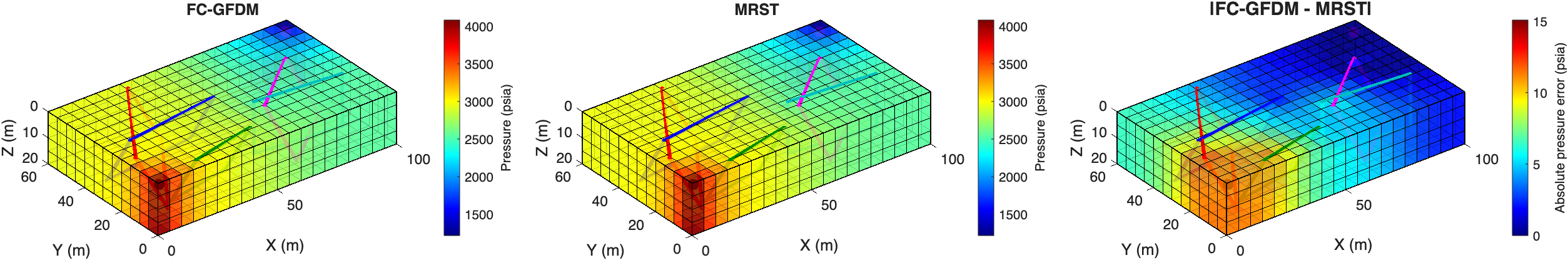}
\caption{Pressure in the tilted fractured reservoir.  Left: \fcgfdm{} pressure
solution; center: MRST pressure solution; right: absolute difference.}
\label{fig:tc5_pressure}
\end{figure}

Figure~\ref{fig:tc5_pressure} shows the \fcgfdm{} and MRST pressure profiles along with the absolute pressure difference plot. The two are qualitatively indistinguishable with an absolute difference peaking at
$15.1$~psia confined near the well cells. 

\begin{figure}[!htbp]
\centering
\includegraphics[width=\textwidth]{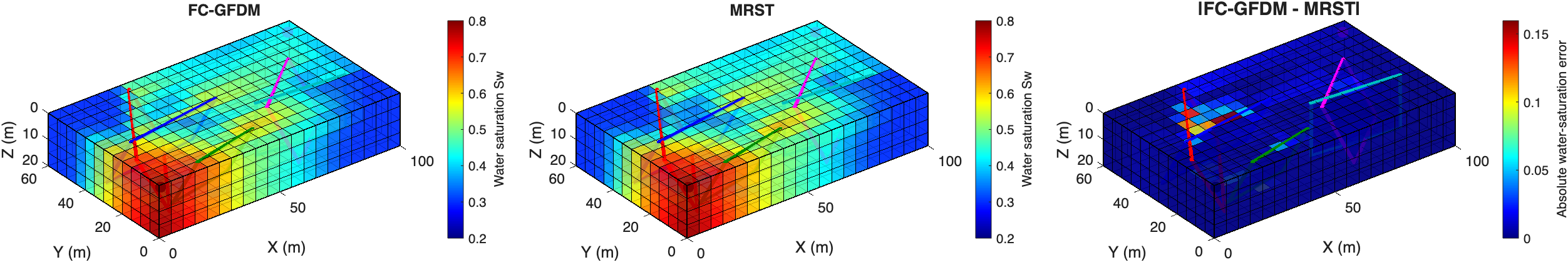}
\caption{Water saturation in the tilted fractured reservoir.  Left: \fcgfdm{}
water saturation; center: MRST water saturation; right: absolute difference.}
\label{fig:tc5_saturation}
\end{figure}

Figure~\ref{fig:tc5_saturation} shows the \fcgfdm{} and MRST water saturation maps at 250 days and the absolute saturation difference. We also observe that the two fields are visually indistinguishable. However, there are some minor differences that we attribute to the calculation of the average distance to the fracture nodes between both methods. 

\begin{figure}[!htbp]
\centering
\includegraphics[width=\textwidth]{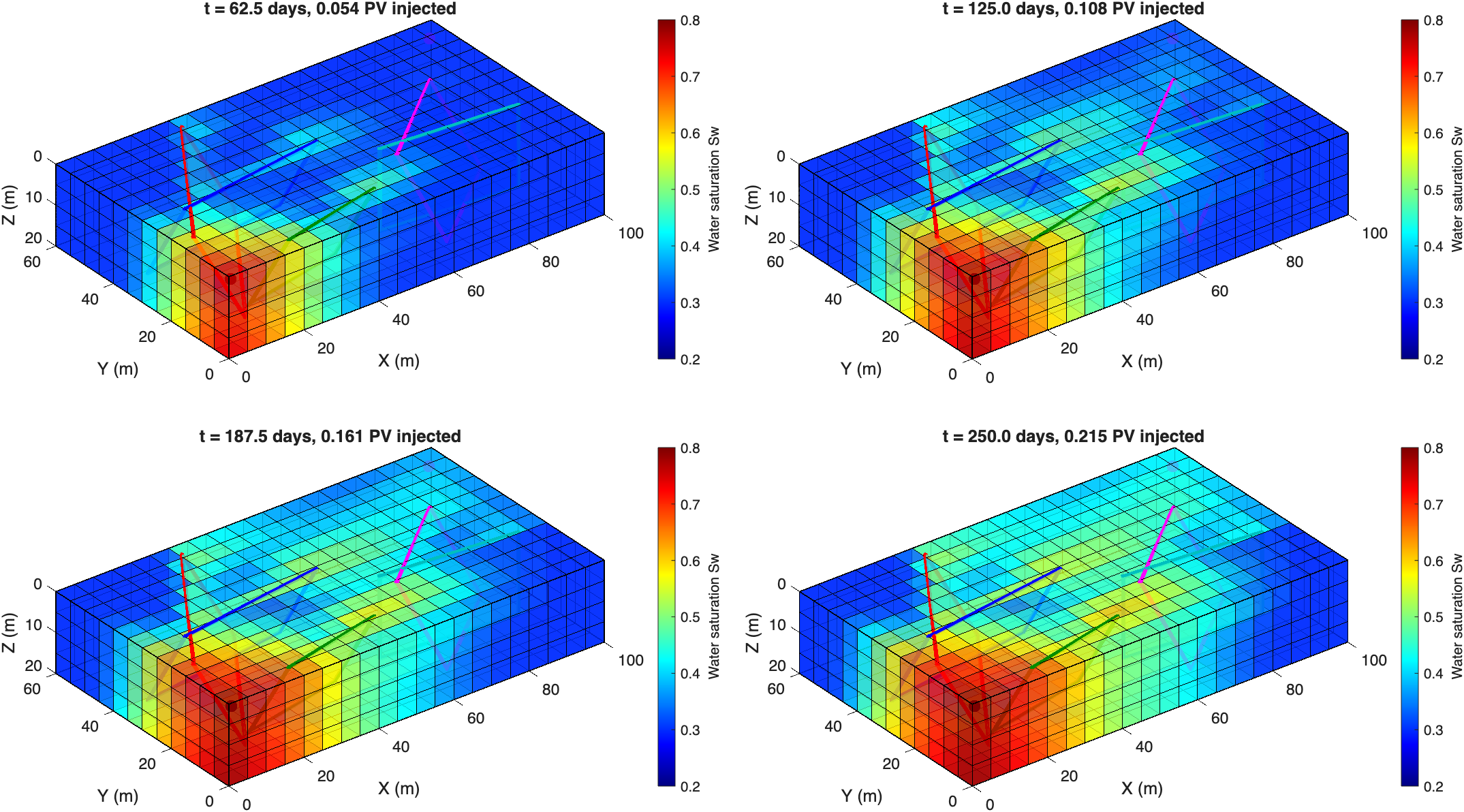}
\caption{\fcgfdm{} water saturation maps at 62.5, 125, 187.5, and 250 days.}
\label{fig:tc5_snapshots}
\end{figure}

\begin{figure}[!htbp]
\centering
\includegraphics[width=0.5\textwidth]{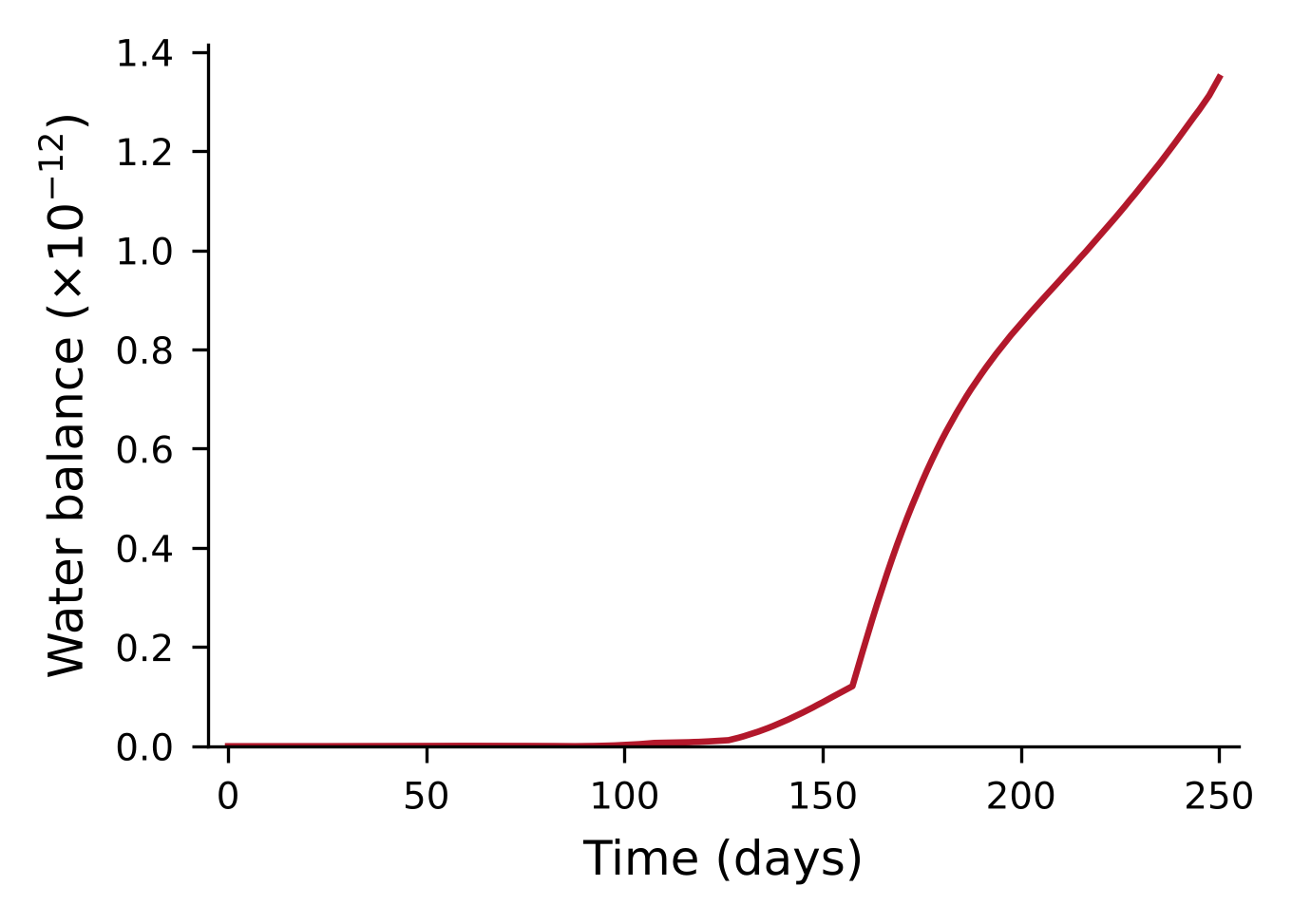}
\caption{Global water balance for the tilted fractures run.}
\label{fig:tc5_balance}
\end{figure}

Figure~\ref{fig:tc5_snapshots} shows the \fcgfdm{} water saturation evolution at different snapshots.
\label{rsp:balance}Figure~\ref{fig:tc5_balance} shows the global water balance for this run, i.e., the change of water in place minus the net injected water relative to the pore volume. For this simulation setup, Newton stops at a residual of $10^{-12}$~m$^{3}$/s and a global water balance of $10^{-9}$ of the injection rate, and the SFI loop at $10^{-8}$ on the saturation change and on the closure residual.
\label{rsp:cost}Table~\ref{tab:tc5_cost} shows that, under this setting, building the operator takes under 2\% of the total simulation time.

\begin{table}[!htbp]
\centering
\caption{Cost of the tilted fractures run.}
\label{tab:tc5_cost}
\begin{tabular}{lcccc}
\toprule
Hardware & Unknowns & Steps & $t_{\mathrm{pre}}$ (s) & $t_{\mathrm{total}}$ (s) \\
\midrule
Apple M5 Pro, MATLAB R2026a & 1198 (960 + 238) & 200 & 0.85 & 45.7 \\
\bottomrule
\end{tabular}
\end{table}


\FloatBarrier
\section{Conclusions}
\label{sec:conclusion}

In this work, we developed a flux-constrained generalized finite difference method
(\fcgfdm{}), a meshless scheme that enforces strict local mass
conservation for Eulerian reservoir simulation on arbitrary point clouds, under the weighted-rank and shared-flux assumptions of Section~\ref{sec:fc_constraint}. The proposed formulation recovers local conservation by augmenting the weighted least squares Taylor system with a KKT flux balance constraint derived from a local flux approximation at the shared faces of the volume stencils, so that the operator recovers the target for any pressure field and is built once for fixed geometry and absolute permeability.  On regular clouds with the two-point target, our method folds the traditional nine-point \gfdm{} footprint onto a five-point stencil. Dual cells, PEBI or centroidal, are built locally on regular or irregular point clouds without a global mesh. Both two-point (\tpfa{}) and multipoint, namely (\mpfao{}), discrete fluxes were implemented in our \fcgfdm{}, with the latter inheriting the consistency of \mpfao{} for non-K-orthogonal settings. Moreover, the rotation-invariant meshless operators allow for the ease of handling fracture planes in arbitrarily oriented and tilted angles directly in three-dimensional space.

Verification against MRST finite volume references was carried out across different
test scenarios. For flow problems, \fcgfdm{}--\tpfa{} reproduced the reference solution to an absolute difference of the order $1\times10^{-5}$~psia; local mass conservation held to round-off with a permeability contrast of 1000:1, whereas \gfdm{} reached 34\% of the inflow in a particular cell; and under refinement, \fcgfdm{} gave the errors of MRST \tpfa{}, second order in pressure and flux. For tensorial flow, our \fcgfdm{}-\mpfao{} captured the rotated pressure field,
indistinguishable from the MRST reference solution, on both regular
and irregular point clouds. The two-phase transport setups showed agreement of the saturation evolution, where the swept region and front position matched the reference in two and three
dimensions, and for regular and irregular clouds with tensorial effects. Finally, we applied \fcgfdm{} to a complex tilted fracture network with the \edfm{} framework and matched the MRST reference solution for pressure and water saturation. \label{rsp:latent}While the objective of this work is to ensure local mass conservation in the meshless coefficients, we intend to pursue in future work the latent advantages of meshless methods, such as complex boundaries, the dynamic addition or removal of nodes, and the use of the meshless derivative coefficients already computed.

\appendix
\numberwithin{equation}{section}

\section{Derivation of the KKT System}
\label{app:kkt}

The flux-constrained operator solves the constrained weighted least squares
problem posed in Section~\ref{sec:kkt}: the weighted Taylor residual
(the weighted least squares Taylor fit~\eqref{eq:fc_min})
is minimized subject to the flux conservation constraint~\eqref{eq:fc_req},
\begin{equation}
  \min_{\mathbf{m}}\;\tfrac{1}{2}\bigl\|[W]^{1/2}([X]\mathbf{m}-\boldsymbol{\phi})\bigr\|^{2},
  \qquad
  \mathbf{c}^{T}\mathbf{m}=C_{\mathrm{flux}}.
  \label{eq:app_obj}
\end{equation}
Here $[X]\in\mathbb{R}^{N_{i}\times5}$ is the coordinate difference matrix~\eqref{eq:X_matrix}, $[W]$ is the diagonal weight matrix of Eq.~\eqref{eq:weight}, $\boldsymbol{\phi}\in\mathbb{R}^{N_{i}}$ is a prescribed data vector, and $C_{\mathrm{flux}}$ is a prescribed scalar target. For the operator column $j$, set $\boldsymbol{\phi}=\mathbf{e}_{j}$, $C_{\mathrm{flux}}=g_{j}$ and $\mathbf{m}=\mathbf{m}_{j}^{i}\in\mathbb{R}^{5}$: its entries are stencil coefficients for the five derivative components, not their values for an unknown pressure field. The constraint direction is $\mathbf{c}=(0,0,1,1,0)^{T}$ for the two-point Laplacian construction; the same derivation applies to any prescribed nonzero $\mathbf{c}$. We use the weighted-rank assumption of Section~\ref{sec:fc_constraint}.

To distinguish rank from conditioning, define
\[
  D_{i}=\operatorname{diag}(r_{m},r_{m},r_{m}^{2},r_{m}^{2},r_{m}^{2}),\qquad
  B_{i}=[W_{i}]^{1/2}[X_{i}]D_{i}^{-1},\qquad r_{m}>0.
\]
Here $[W_{i}]$ is the weight matrix. Multiplication by $D_{i}^{-1}$ divides the linear coordinate terms by $r_{m}$ and the quadratic terms by $r_{m}^{2}$, giving dimensionless local coordinates. This scaling preserves rank. Full weighted rank ensures that $[A_{i}]$ is invertible, but does not guarantee good conditioning. The conditioning of the scaled weighted reconstruction can be assessed using $\kappa_{2}(B_{i})$.

Introducing the multiplier $\mu$, the Lagrangian combines the objective with
the constraint,
\begin{equation}
  \mathcal{L}(\mathbf{m},\mu)=
  \tfrac{1}{2}([X]\mathbf{m}-\boldsymbol{\phi})^{T}[W]([X]\mathbf{m}-\boldsymbol{\phi})
  +\mu\bigl(\mathbf{c}^{T}\mathbf{m}-C_{\mathrm{flux}}\bigr),
  \label{eq:app_lagrangian}
\end{equation}
which on expanding the quadratic term reads
\begin{equation}
  \mathcal{L}=\tfrac{1}{2}\bigl[\mathbf{m}^{T}[X]^{T}[W][X]\mathbf{m}
    -2\boldsymbol{\phi}^{T}[W][X]\mathbf{m}+\boldsymbol{\phi}^{T}[W]\boldsymbol{\phi}\bigr]
    +\mu\bigl(\mathbf{c}^{T}\mathbf{m}-C_{\mathrm{flux}}\bigr).
  \label{eq:app_expanded}
\end{equation}
Setting $\partial\mathcal{L}/\partial\mathbf{m}=\mathbf{0}$ gives
\begin{equation}
  [X]^{T}[W][X]\mathbf{m}-[X]^{T}[W]\boldsymbol{\phi}+\mu\mathbf{c}=\mathbf{0}
  \quad\Longrightarrow\quad
  [X]^{T}[W][X]\mathbf{m}+\mu\mathbf{c}=[X]^{T}[W]\boldsymbol{\phi},
  \label{eq:app_kkt1}
\end{equation}
while $\partial\mathcal{L}/\partial\mu=0$ recovers the constraint
\begin{equation}
  \mathbf{c}^{T}\mathbf{m}-C_{\mathrm{flux}}=0.
  \label{eq:app_kkt2}
\end{equation}
Combining~\eqref{eq:app_kkt1} and~\eqref{eq:app_kkt2} into matrix form, and
writing $[A]=[X]^{T}[W][X]$, the weighted matrix of
Eq.~\eqref{eq:normal_eqs}, and $\mathbf{b}=[X]^{T}[W]\boldsymbol{\phi}$, yields
the $(5{+}1)\times(5{+}1)$ KKT system
\begin{equation}
  \begin{pmatrix} [A] & \mathbf{c} \\ \mathbf{c}^{T} & 0 \end{pmatrix}
  \begin{pmatrix} \mathbf{m} \\ \mu \end{pmatrix}
  =
  \begin{pmatrix} \mathbf{b} \\ C_{\mathrm{flux}} \end{pmatrix}.
  \label{eq:app_kkt}
\end{equation}
From the first block equation $[A]\mathbf{m}+\mu\mathbf{c}=\mathbf{b}$,
\begin{equation}
  \mathbf{m}=[A]^{-1}(\mathbf{b}-\mu\mathbf{c})
    =[A]^{-1}\mathbf{b}-\mu[A]^{-1}\mathbf{c},
  \label{eq:app_m_inter}
\end{equation}
and substituting into the constraint $\mathbf{c}^{T}\mathbf{m}=C_{\mathrm{flux}}$
gives
$\mathbf{c}^{T}[A]^{-1}\mathbf{b}-\mu\,\mathbf{c}^{T}[A]^{-1}\mathbf{c}=C_{\mathrm{flux}}$,
hence
\begin{equation}
  \mu=\frac{\mathbf{c}^{T}[A]^{-1}\mathbf{b}-C_{\mathrm{flux}}}
           {\mathbf{c}^{T}[A]^{-1}\mathbf{c}}.
  \label{eq:app_mu}
\end{equation}
Defining the positive scalar $\gamma=\mathbf{c}^{T}[A]^{-1}\mathbf{c}$, the
$\gamma_{i}$ of Eq.~\eqref{eq:fc_operator}, and
substituting~\eqref{eq:app_mu} into~\eqref{eq:app_m_inter},
\begin{equation}
  \mathbf{m}=\underbrace{[A]^{-1}\mathbf{b}}_{\mathbf{m}_{\mathrm{unc}}}
    -\frac{1}{\gamma}[A]^{-1}\mathbf{c}
     \bigl(\mathbf{c}^{T}[A]^{-1}\mathbf{b}-C_{\mathrm{flux}}\bigr).
  \label{eq:app_solution}
\end{equation}
Writing $\mathbf{m}_{\mathrm{unc}}=[A]^{-1}\mathbf{b}$ for the unconstrained
solution gives
\begin{equation}
  \mathbf{m}=\mathbf{m}_{\mathrm{unc}}
    -\frac{1}{\gamma}[A]^{-1}\mathbf{c}
     \bigl(\mathbf{c}^{T}\mathbf{m}_{\mathrm{unc}}-C_{\mathrm{flux}}\bigr).
  \label{eq:app_interp}
\end{equation}
\label{rsp:appcorr}The correction removes the scalar constraint defect $\mathbf{c}^{T}\mathbf{m}_{\mathrm{unc}}-C_{\mathrm{flux}}$ in the direction $[A]^{-1}\mathbf{c}$, scaled by $1/\gamma$, and enforces the prescribed coefficient constraint. A zero-sum target row returns zero for a constant pressure. Local conservation additionally requires equal-and-opposite shared face fluxes, as specified in Section~\ref{sec:fc_constraint}.  This furnishes the KKT system~\eqref{eq:kkt}
and the flux-constrained operator~\eqref{eq:fc_operator} of
Section~\ref{sec:kkt}; solving it for each basis vector
$\boldsymbol{\phi}=\mathbf{e}_{j}$ assembles the operator
$[M_{i}^{\,\mathrm{FC}}]$~\eqref{eq:Mfc} column by column.

\end{document}